\documentclass[11pt]{article}
\usepackage[a4paper,margin=1in]{geometry}
\usepackage{amsmath,amssymb,amsthm,mathtools}
\usepackage{microtype,enumitem,booktabs}
\usepackage{tikz}
\usepackage{float}
\usepackage{hyperref}
\newtheorem{theorem}{Theorem}[section]
\newtheorem{lemma}[theorem]{Lemma}

\newtheorem{corollary}[theorem]{Corollary}
\newtheorem{assumption}[theorem]{Assumption}
\newtheorem{remark}[theorem]{Remark}
\newcommand{\C}{\mathbb C}
\newcommand{\T}{\mathbb T}
\newcommand{\cH}{\mathcal H}
\newcommand{\ba}{\mathbf a}
\newcommand{\bb}{\mathbf b}
\newcommand{\bg}{\boldsymbol\gamma}
\newcommand{\bh}{\mathbf h}
\newcommand{\Id}{\mathrm I}
\newcommand{\fl}{\operatorname{fl}}
\newcommand{\diag}{\operatorname{diag}}
\newcommand{\off}{\operatorname{off}}
\newcommand{\Tmat}{\mathsf T}
\newcommand{\norm}[1]{\left\lVert#1\right\rVert}
\numberwithin{equation}{section}
\title{Numerical Stability of the Inverse Nonlinear Fast Fourier Transform on $\mathrm{SU}(2)$}
\author{Hongkang Ni\thanks{\href{mailto:hongkang@stanford.edu}{hongkang@stanford.edu}}\qquad
Lexing Ying\thanks{\href{mailto:lexing@stanford.edu}{lexing@stanford.edu}}\\[0.5em]
{\small Stanford University, Stanford, CA 94305, United States}}
\date{}
\begin{document}
\maketitle
\begin{abstract}
Efficient and stable inversion of the nonlinear Fourier transform is important in inverse scattering and quantum signal processing.
We prove numerical stability of the divide-and-conquer inverse nonlinear
fast Fourier transform on $\mathrm{SU}(2)$ under an outerness assumption
on the first input polynomial. Under the standard floating-point arithmetic
model, we obtain a relative error bound of $O(\eta^{-1}n^{3/2}u)$,
where $n$ is the input length, $u$ is unit roundoff, and the second input
polynomial is bounded in modulus by $1-\eta$ on the unit circle.
The proof combines local FFT error estimates with a backward error
construction on the recursion tree: the adjoint of the stripping map with
prescribed parameters lifts a child perturbation to its parent while
preserving the previously computed parameters.
A perturbation estimate for the triangular factor at the root then
converts this backward error into a forward error bound.
\end{abstract}

\section{Introduction}\label{sec:setting}

For a finite complex vector $\bg=(\gamma_0,\ldots,\gamma_{n-1})^T\in\C^n$,
the $\mathrm{SU}(2)$ nonlinear Fourier transform (NLFT) is the pair of Laurent
polynomials $(a,b)$ defined on $|z|=1$ by
\begin{equation}\label{eq:defn nlft}
 \begin{pmatrix}a(z)&b(z)\\-{b^*(z)}&{a^*(z)}\end{pmatrix}
 =\prod_{k=0}^{n-1}\frac{1}{\sqrt{1+|\gamma_k|^2}}
   \begin{pmatrix}1&\gamma_k z^k\\
                  -\overline{\gamma_k}z^{-k}&1\end{pmatrix},
\end{equation}
where $f^*(z):=\overline{f(1/\bar z)}$ for a scalar Laurent polynomial $f$,
and the factors are ordered by increasing $k$ from left to
right~\cite[Section 2.1]{ni2025inverse}. Each factor is unitary with determinant one,
so $|a|^2+|b|^2=1$ on the unit circle. The inverse NLFT problem is to recover
$\bg$ from the coefficients of an admissible pair $(a,b)$.

The inverse nonlinear fast Fourier transform (INLFFT) algorithm of Ni--Sarkar--Ying--Lin~\cite[Algorithm 1]{ni2025inverse}
computes $\bg$ by a divide-and-conquer approach, using $O(n\log^2 n)$ arithmetic operations. Under an outerness condition, the stability
analysis in that paper gives a bit requirement quadratic in $\log n$ for a
fixed outer margin. The argument here combines perturbations of the input
coefficients throughout the recursion and converts them to parameter error
once, at the root. This yields a bit requirement linear in $\log n$.

Let $\T=\{z\in\C:|z|=1\}$, with normalized arclength measure.
Fix an integer $n\ge1$ and $0<\eta\le1$. 
We assume
\begin{equation}\label{eq:input}
 |a^*(z)|^2+|b(z)|^2=1\quad(z\in\T),\qquad
 \|b\|_{L^\infty(\T)}\le1-\eta.
\end{equation}
We also assume that $a^*$ is outer: it has no zeros in the open unit
disc and $a^*(0)>0$. The margin in \eqref{eq:input} excludes zeros on
the unit circle. {The outerness condition arises naturally in many applications of NLFT, including quantum signal processing~\cite{alexis2026infinite,ni2025inverse} and soliton-free inverse scattering~\cite{tsai2005nlft, borghese2018long, vaibhav2018fast}. }

\begin{theorem}[Forward stability of INLFFT]\label{thm:main}
Let degree-$(n-1)$ polynomials $a^*$ and $b$ satisfy \eqref{eq:input}, with $a^*$ having no zeros in
the open unit disc and $a^*(0)>0$.
Implement the INLFFT algorithm, as specified in
Section~\ref{sec:algorithm}, under the standard floating-point computation model
(Assumption~\ref{ass:fft}), and denote the unit roundoff by $u$.
There are absolute constants $C_*,c_*>0$ such that
\begin{equation}\label{eq:smallness}
 C_*\eta^{-1}n^{3/2}u\le c_*
\end{equation}
guarantees that every division is well defined and that the returned
vector $\widehat\bg$ satisfies
\begin{equation}\label{eq:main}
 \|\widehat\bg-\bg\|_2
 \le C_*\eta^{-1}n^{3/2}u\|\bg\|_2.
\end{equation}
\end{theorem}

For binary floating-point arithmetic with $r$ bits of precision, the unit
roundoff is $u=2^{-r}$. Theorem~\ref{thm:main} therefore gives the following
sufficient precision bound.

\begin{corollary}[Bit requirement]\label{cor:bits}
Assume the input and arithmetic hypotheses of Theorem~\ref{thm:main},
and let $0<\epsilon\le1$.
To achieve relative accuracy $\epsilon$ with INLFFT, it suffices to use
$r$ bits of precision with
\[
 r\ge\tfrac32\log_2n+\log_2(1/\eta)
       +\log_2(1/\epsilon)+C_0,
\]
where $C_0$ is an absolute constant.
\end{corollary}

\subsection{Related work}\label{sec:related}
Nonlinear Fourier analysis has its origins in inverse scattering and the
study of integrable nonlinear PDEs~\cite{faddeev1987hamiltonian}.
The finite $\mathrm{SU}(2)$ NLFT and its inversion by layer stripping
are part of the nonlinear Fourier theory developed by Tsai~\cite{tsai2005nlft}.
More recently, Alexis, Mnatsakanyan, and Thiele~\cite{alexis2024quantum} established a
connection between nonlinear Fourier analysis and quantum signal processing
(QSP), a framework for designing quantum algorithms.

Ni, Sarkar, Ying, and Lin~\cite{ni2025inverse} introduced the INLFFT
algorithm, which accelerates ordinary layer stripping through a
divide-and-conquer recursion.
Under the same outerness and
uniform-gap assumptions,
their analysis gives a quasi-polynomial error amplification bound and
shows that INLFFT achieves target accuracy $\epsilon$ with
\[
 O\left((\log n)^2+\log n\log(1/\eta)+\log(1/\epsilon)\right)
\]
bits of precision~\cite[Theorem 5.6]{ni2025inverse}.
Theorem~\ref{thm:main} sharpens the analysis of this algorithm to the
explicit relative error bound $C\eta^{-1}n^{3/2}u$, and
Corollary~\ref{cor:bits} reduces the sufficient precision to
$O\left(\log n+\log(1/\eta)+\log(1/\epsilon)\right)$ bits under the same assumptions.

Further connections between NLFT, QSP, and generalized QSP are discussed
in~\cite{ni2025inverse} and surveyed in~\cite{lin2026mathematical}.
Accurate computation of QSP phase factors has motivated a range of
algorithms~\cite{GilyenSuLowEtAl2019,Haah2019,DongLinNiEtAl2024_iqsp,DongLinNiEtAl2024_newton,ni2026fast,ni2025inverse}.
On the stability side,
Haah~\cite{Haah2019} proved that $O(n\log(n/\epsilon))$ bits suffice for
his product-decomposition algorithm. This bound does not establish
stability at precision logarithmic in $n$.
Alexis, Lin, Mnatsakanyan, Thiele, and Wang~\cite{alexis2026infinite}
introduced the Riemann--Hilbert--Weiss algorithm, which uses NLFT to
recover individual phase factors independently by solving linear systems
and comes with a stability guarantee.
Ni and Ying~\cite{ni2026fast} exploit the displacement structure of these
systems in their Half-Cholesky method, connecting the
Riemann--Hilbert--Weiss formulation to Schur-type recursions.
For ordinary layer stripping, the analysis
in~\cite[Theorem 5.5]{ni2025inverse} establishes a sufficient precision of
$O\left(\log n+\log(1/\eta)+\log(1/\epsilon)\right)$ bits under the
outerness and uniform-gap assumptions.

The divide-and-conquer structure of INLFFT has a counterpart in
superfast solvers for positive definite Toeplitz systems, whose Schur
recursions are closely related to the $\mathrm{SU}(1,1)$ NLFT.
Ammar and Gragg~\cite{Ammar1988superfast,ammar1989numerical} combine Schur
recursion with FFT polynomial arithmetic to obtain $O(n\log^2 n)$ algorithms.
Chandrasekaran and Sayed~\cite{Chandrasekaran1996stabilizing}
and Stewart and Van Dooren~\cite{stewart1997stability}
establish stability results for suitably implemented sequential
generalized Schur algorithms.
These analyses do not cover the superfast divide-and-conquer algorithms.

\subsection{Notations and preliminaries}\label{sec:notation}

We write
$\fl(\cdot)$ for floating-point evaluation, and $\mathbf x*\mathbf y$ for
the convolution of coefficient vectors $\mathbf x,\mathbf y$.
For an integer $r\ge0$, put $\cH_r=\C^{r\times2}$ with Frobenius norm,
where $\cH_0=\{0\}$. On operators or matrices, a star denotes the
adjoint or conjugate transpose. Matrix norms without a subscript are operator
$2$-norms. Polynomial coefficient norms agree
with $L^2(\T)$ norms. For a $2\times2$ matrix polynomial $Y$ we write
$\|Y\|_{2,F}^2=\int_\T\|Y(z)\|_F^2$ and
$\|Y\|_\infty=\sup_{z\in\T}\|Y(z)\|$.

The constants $C,c>0$ and their primed or subscripted variants below are absolute, and never depend on $n,\eta,u$,
or the input. They may change between formulas. Within a single formula,
each constant symbol has a fixed value.

Further notation will be introduced as needed. We use the following conventions.
\begin{itemize}[itemsep=0em]
  \item Undecorated letters, such as $G,\bg$, denote the results of the exact algorithm.
  \item Letters with hats, such as $\widehat{G},\widehat{\bg}$, denote quantities obtained during floating-point computation.
  \item Letters with tildes, such as $\widetilde{Q}$, denote auxiliary quantities that are not computed during the floating-point computation but are used in the analysis.
  \item Boldface letters, such as $\mathbf{a},\bg$, denote column vectors.
  \item Calligraphic letters, such as $\mathcal{S}$, denote linear maps on spaces $\cH_r$.
\end{itemize}

We use the standard floating-point arithmetic model; see~\cite{Higham}.

\begin{assumption}[Arithmetic implementation]\label{ass:fft}
Basic real operations, square roots, and complex division satisfy the
usual relative-error bounds, with absolute constants times unit roundoff
$u$. Zero inputs are preserved. Polynomial products and their fixed-size
sums use the FFT implementation specified in Section~\ref{sec:local}.
Normalization of \eqref{eq:rotation} uses the same stable basic operations.
Coefficient copying, conjugation, reversal, and sign changes are exact.
Overflow and underflow are excluded.
\end{assumption}

\subsection{The layer stripping and INLFFT algorithms}\label{sec:algorithm}
The layer stripping algorithm is the most basic way to solve the inverse NLFT problem. The INLFFT algorithm is another algorithm that computes the same layer stripping sequence, but it uses a divide-and-conquer strategy and is more efficient. We will describe both algorithms in this section in a self-contained manner, and we refer to~\cite{ni2025inverse} for more details.

\subsubsection{Exact layer stripping}
Write $a^*_0=a^*$ and $b_0=b$ for the input polynomials, and consider the coefficient matrix $G_0$ defined by
\begin{equation}\label{eq:input-polys}
 a_0^*(z)=\sum_{j=0}^{n-1}a_{j,0}z^j,\qquad
 b_0(z)=\sum_{j=0}^{n-1}b_{j,0}z^j,\qquad
 G_0=(\ba_0,\bb_0)\in\C^{n\times2}.
\end{equation}
Here $\ba_0 = (a_{0,0}, a_{1,0}, \ldots, a_{n-1,0})^T$ and $\bb_0 = (b_{0,0}, b_{1,0}, \ldots, b_{n-1,0})^T$ are the displayed coefficient columns. Set $B:=\|\bb_0\|_2$. Parseval gives $\|G_0\|_F=1$.

For $h\in\C$, define
\begin{equation}\label{eq:rotation}
 \rho(h)=\sqrt{1+|h|^2},\qquad
 \Theta(h)=\rho(h)^{-1}
 \begin{pmatrix}1&-h\\\bar h&1\end{pmatrix}.
\end{equation}
The layer stripping algorithm starts from $G_0=(\ba_0,\bb_0)\in\cH_n$. At a state 
$$G_k=(\ba_k,\bb_k) = \begin{pmatrix}
        a_{0,k} & b_{0,k} \\
        a_{1,k} & b_{1,k} \\
          \vdots & \vdots\\
          a_{n-k-1,k} & b_{n-k-1,k}
\end{pmatrix}\in\cH_{n-k},$$
define its pivot as
$p_k:=a_{0,k}$. The exact stripping parameter is $\gamma_k=b_{0,k}/a_{0,k}$.
Rotate the columns by $\Theta(\gamma_k)$, delete the last entry of the
first column and the first entry of the second to get a new state $G_{k+1}\in\cH_{n-k-1}$:
\begin{equation}
\label{eq:G_n recurrence}
G_k\Theta(\gamma_k) = \begin{pmatrix}
       c_{0} & 0 \\
       c_{1} & d_{1} \\
        \vdots & \vdots\\
        c_{n-k-1} & d_{n-k-1}
       \end{pmatrix}\xrightarrow[]{\text{delete-realign}}
 \begin{pmatrix}
       c_{0} & d_{1} \\
        c_{1} & d_{2} \\
        \vdots & \vdots\\
        c_{n-k-2} & d_{n-k-1}
       \end{pmatrix}:= G_{k+1}.
\end{equation}
Repeat this process to obtain the \textit{layer stripping sequence} $\bg=(\gamma_0,\ldots,\gamma_{n-1})^T$, which is the desired output.
The leading first-column entry after a nonterminal step obeys
\begin{equation}\label{eq:pivot-growth}
 p_{k+1}=\rho(\gamma_k)p_k.
\end{equation}
Thus a nonzero first pivot guarantees all subsequent exact divisions.

\begin{remark}\label{rmk:extended-stripping}
  The layer stripping procedure is well-defined for any two-column matrix with non-zero pivot. Even if $G_0$ is not the coefficient matrix of polynomials satisfying \eqref{eq:input}, we still call the resulting $\bg$ the layer stripping sequence of $G_0$.
\end{remark}

\subsubsection{The INLFFT algorithm}
For a block of length $s$, the reversal uses its length, even when the
polynomial has smaller degree:
\[
 f^{\sharp_s}(z)=z^s f^*(z).
\]
Define the elementary polynomial matrix and its ordered product by
\begin{equation}\label{eq:block}
 \Phi_h(z)=\rho(h)^{-1}
 \begin{pmatrix}z&h\\-z\bar h&1\end{pmatrix},\qquad
 Q[\bh](z)=\Phi_{h_0}(z)\cdots\Phi_{h_{s-1}}(z).
\end{equation}
For $\bh\in\C^s$, this product has the form
\begin{equation}\label{eq:eta-xi}
 Q[\bh]=
 \begin{pmatrix}\eta[\bh]^{\sharp_s}&\xi[\bh]\\
 -\xi[\bh]^{\sharp_s}&\eta[\bh]\end{pmatrix}.
\end{equation}
This defines the scalar polynomials $\eta[\bh],\xi[\bh]$;
the subscripted or bracketed polynomial $\eta$ is distinct from the
margin $\eta$. They agree with the block notation of~\cite{ni2025inverse}.
Their degrees are at most $s-1$, whereas $Q[\bh]$ can have degree $s$.
For $s=1$, they are $1/\rho(h_0)$ and $h_0/\rho(h_0)$.
For adjacent blocks, $Q[\bh_L\bh_R]=Q[\bh_L]Q[\bh_R]$.
Every such product is unitary pointwise on $\T$.

For a coefficient pair $X=(\ba,\bb)\in\cH_s$, write $
 a^*(z)=\sum_{j=0}^{s-1}a_jz^j,\ 
 b(z)=\sum_{j=0}^{s-1}b_jz^j$ in the same convention as \eqref{eq:input-polys}.
The matrix used to strip a block acts on the polynomial column $(a^*,b)^T$:
\begin{equation}\label{eq:R}
 R[\bh](z)=z^{-s}
 \begin{pmatrix}\eta[\bh]^{\sharp_s}&\xi[\bh]^{\sharp_s}\\
 -\xi[\bh]&\eta[\bh]\end{pmatrix}
 =z^{-s}JQ[\bh]^TJ,\qquad J=\diag(1,-1).
\end{equation}
Thus $R[\bh_L\bh_R]=R[\bh_R]R[\bh_L]$.
Let $\Pi_r$ select degrees $0,\ldots,r-1$ in each component of a
Laurent polynomial pair, with $\Pi_0=0$. For coefficient states,
$\mathcal{P}_m^{(s)}:\cH_s\to\cH_m$ selects the first $m$ rows and
$\mathcal{E}_m^{(s)}=(\mathcal{P}_m^{(s)})^*$ is zero extension.

The INLFFT algorithm computes the layer stripping sequence recursively, in a binary tree fashion illustrated later in Figure~\ref{fig:recursion-tree}. When processing the interval $I=[\ell,\ell+s)$, the input is $\widehat G_I=(\widehat\ba_I,\widehat\bb_I)$. 
Its row $j$ is $(\widehat a_{j,I},\widehat b_{j,I})$.
Let $\widehat a_I^*,\widehat b_I$ be the polynomials with these two
coefficient columns. 
For $s>1$, write $m=\lceil s/2\rceil$, and recurse on the left child $I_L=[\ell,\ell+m)$ and the right child $I_R=[\ell+m,\ell+s)$.
The call on $I$ returns the parameter vector $\widehat\bg_I$ and the
matrix polynomial $\widehat Q_I$. 
The detailed floating-point recursion is the following.
\begin{enumerate}[label={Step \arabic*.},ref=\arabic*,leftmargin=*]
\item\label{step:leaf} For $s=1$, let $I = [\ell, \ell+1)$. Compute $\widehat\gamma_\ell=
\fl(\widehat b_{0,I}/\widehat a_{0,I})$ and
$\widehat Q_I=\fl(\Phi_{\widehat\gamma_\ell}(z))$, and return
$\widehat\bg_I=(\widehat\gamma_\ell)$ and $\widehat Q_I$.
\item\label{step:left-recursion} For $s>1$, call the left recursion on
$\widehat G_{I_L}=\mathcal{P}_m^{(s)}\widehat G_I$, obtaining
$\widehat\bg_{I_L}$ and $\widehat Q_{I_L}$.
\item\label{step:right-input} Form $\widehat R_{I_L} = z^{-m}J\widehat Q_{I_L}^TJ$ as in \eqref{eq:R}.
Then compute the right input
\begin{equation}\label{eq:computed-right}
 \widehat G_{I_R}=
 \Pi_{s-m}\fl\!\left(\widehat R_{I_L}
             \binom{\widehat a_I^*}{\widehat b_I}\right).
\end{equation}
The projection is identified with its coefficient matrix.
\item\label{step:right-recursion} Call the right recursion on $\widehat G_{I_R}$, obtaining
$\widehat\bg_{I_R}$ and $\widehat Q_{I_R}$.
\item\label{step:merge} Compute the second column of
$\widehat Q_{I_L}\widehat Q_{I_R}$ by FFT convolution, obtaining
$(\widehat\xi_I,\widehat\eta_I)^T$, and construct
\[
\widehat Q_I=
 \begin{pmatrix}
 \widehat\eta_I^{\sharp_s}&\widehat\xi_I\\[4pt]
 -\widehat\xi_I^{\sharp_s}&\widehat\eta_I
 \end{pmatrix},\qquad
 \widehat\bg_I=
 \begin{pmatrix}\widehat\bg_{I_L}\\\widehat\bg_{I_R}\end{pmatrix}.
\]
Return $\widehat\bg_I$ and $\widehat Q_I$.
\end{enumerate}
At the root $\widehat G_{[0,n)}=G_0$; the input coefficients are treated
as the given data. Steps~\ref{step:right-input} and~\ref{step:merge} are respectively (39) and (40)
of~\cite{ni2025inverse}. The same procedure in exact arithmetic gives $G_I,Q_I$
and the scalar blocks $\eta_I=\eta[\bg_I]$, $\xi_I=\xi[\bg_I]$.
For later comparison, define
\begin{equation}\label{eq:tilde-blocks}
 \widetilde Q_I=Q[\widehat\bg_I],\quad
 \widetilde R_I=R[\widehat\bg_I],\quad
 \widetilde\eta_I=\eta[\widehat\bg_I],\quad
 \widetilde\xi_I=\xi[\widehat\bg_I].
\end{equation}
These auxiliary blocks use the same computed parameters as the stored
blocks, with exact normalization and multiplication.

\subsubsection{The recursion tree and execution order}\label{sec:execution}
\begin{figure}[htbp]
\centering
\begin{tikzpicture}[
  every node/.style={font=\small},
  call/.style={draw,rounded corners=2pt,fill=black!3,
               align=center,minimum width=1.7cm,inner sep=5pt},
  edge/.style={->,semithick},
  dependency/.style={->,dashed,semithick}]
\node[call] (root) at (0,0) {$[0,4)$\\return 7};
\node[call] (left) at (-3.1,-1.5) {$[0,2)$\\return 3};
\node[call] (right) at (3.1,-1.5) {$[2,4)$\\return 6};
\node[call] (leaf0) at (-4.7,-3.1)
  {$[0,1)$\\$\widehat\gamma_0$\\return 1};
\node[call] (leaf1) at (-1.55,-3.1)
  {$[1,2)$\\$\widehat\gamma_1$\\return 2};
\node[call] (leaf2) at (1.55,-3.1)
  {$[2,3)$\\$\widehat\gamma_2$\\return 4};
\node[call] (leaf3) at (4.7,-3.1)
  {$[3,4)$\\$\widehat\gamma_3$\\return 5};
\draw[edge] (root) -- (left);
\draw[edge] (root) -- (right);
\draw[edge] (left) -- (leaf0);
\draw[edge] (left) -- (leaf1);
\draw[edge] (right) -- (leaf2);
\draw[edge] (right) -- (leaf3);
\draw[dependency] (left.east) --
  node[above,align=center,font=\footnotesize]
       {Step~\ref{step:right-input} at $[0,4)$\\forms $\widehat G_{[2,4)}$} (right.west);
\end{tikzpicture}
\caption{The recursion tree for $n=4$. The return numbers give the
postorder completion ranks. The dashed arrow indicates the formation
of the right input between the two child calls.}
\label{fig:recursion-tree}
\end{figure}
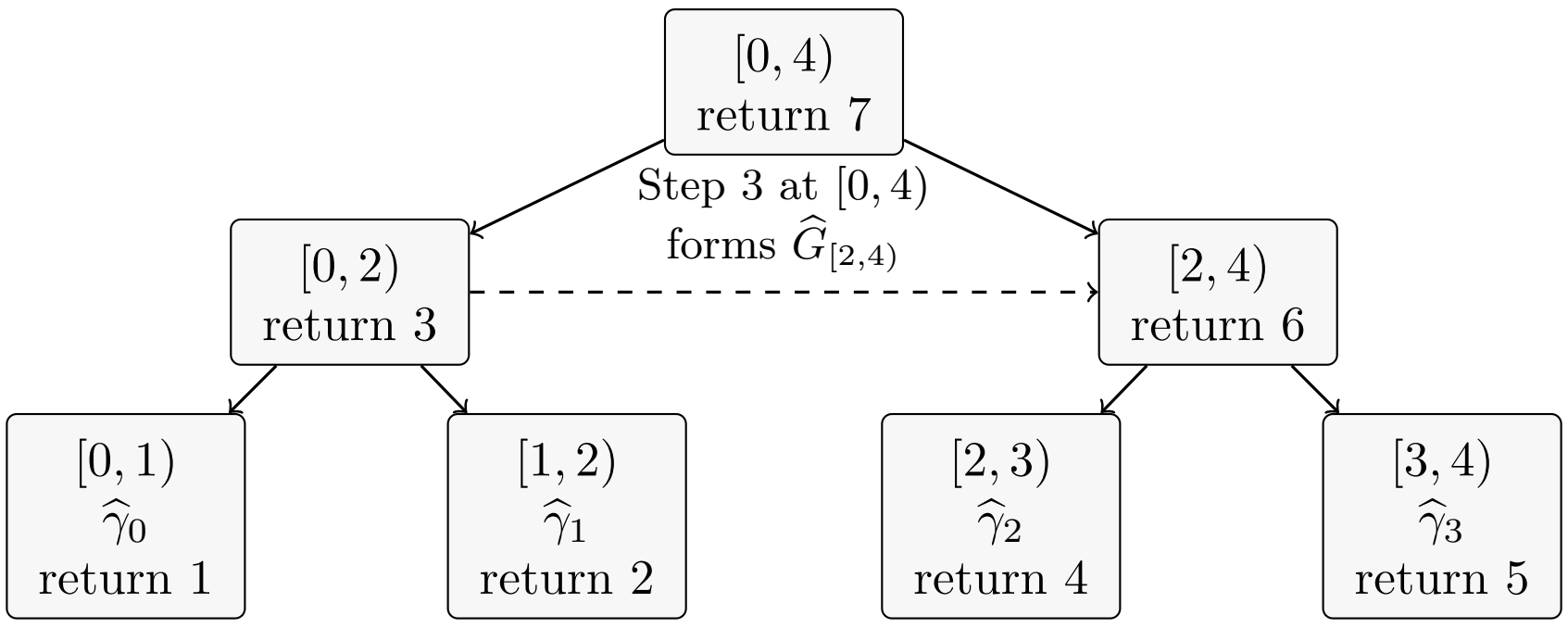

In the INLFFT algorithm, the recursive calls form a binary tree rooted at $[0,n)$. A node
$I=[\ell,r)$ receives $\widehat G_I$ and returns
$(\widehat\bg_I,\widehat Q_I)$; its children are the consecutive
intervals $I_L$ and $I_R$ defined above. A leaf $[j,j+1)$ computes the
single parameter $\widehat\gamma_j$. The calls return in postorder:
the left child returns first, then the right child, then their parent.
Input formation occurs during this traversal. In particular, Step~\ref{step:right-input}
at $I$ forms $\widehat G_{I_R}$ after $I_L$ has returned and before
the call on $I_R$ begins. Figure~\ref{fig:recursion-tree} shows this
order for $n=4$.

Since every index in $I_L$ precedes every index in $I_R$, the leaf
divisions compute $\widehat\gamma_0,\widehat\gamma_1,\ldots$ in
increasing index order. At any pause in this execution, let $k$ be the
number of completed leaf divisions and write
\begin{equation}\label{eq:prefix}
 \widehat\bg^{(k)}
   =(\widehat\gamma_0,\ldots,\widehat\gamma_{k-1})^T.
\end{equation}
For $k=0$ this is the empty vector, with norm zero. Immediately after
the call on $I=[\ell,r)$ returns, $k=r$. The current node and
algorithmic step locate the pause; $k$ records the parameters available
at that point. In Figure~\ref{fig:recursion-tree}, $k=2$ both just after
$[0,2)$ returns and just after the root's Step~\ref{step:right-input} forms
$\widehat G_{[2,4)}$, although the latter state includes one more input.

A node input is \emph{formed} when its full coefficient matrix has
been supplied at the root, copied by the left projection, or computed
by a completed Step~\ref{step:right-input} for a right child. It is then available even if
the call using it has not yet begun or returned. Bounds at a pause
apply to the inputs formed and the Step~\ref{step:right-input} operations completed from
the start of the computation through that point.

\subsection{Method and outline of the paper}\label{sec:method}

The forward stability result in Theorem~\ref{thm:main} follows by combining
a backward error bound with conditioning estimates. The main step of the backward error analysis is to
construct, at each completed node $I$, a perturbed input
$\widehat G_I+\Delta G_I$ satisfying the annihilation equations for the
computed parameters $\widehat\bg_I$.
Here the backward error concerns layer stripping extended to arbitrary
coefficient pairs: the perturbed inputs need not satisfy the normalization
in \eqref{eq:input}.
Lemma~\ref{lem:compose} uses the adjoint of the stripping map to lift a
perturbation of a right-child input to its parent without changing the
equations determining the left-child parameters. The parent perturbation
is bounded by the sum of the two child perturbation bounds and the local FFT defect norm $\|H_I\|_F$.
Standard FFT error estimates control $H_I$. Iterating this construction
up the recursion tree produces a perturbed root input $G_0+\Delta G_0$
satisfying the annihilation equations for $\widehat\bg$. Finally, a conditioning estimate converts this perturbation analysis to a forward stability result.

The paper is organized as follows. Section~\ref{sec:stripping} formulates stripping with prescribed parameters as a linear map. Section~\ref{sec:lift} decomposes a parent perturbation into child perturbations and a local FFT defect, and Section~\ref{sec:local} bounds these local defects. Section~\ref{sec:global} assembles the root perturbation for a completed run, assuming no division by zero occurs. Section~\ref{sec:root} establishes conditioning estimates and converts the perturbation bound into a forward stability bound. Finally, Section~\ref{sec:closure} uses the completed-prefix extension to prove that division by zero never occurs and closes the output bound via an absorption argument.

\section{The stripping map}\label{sec:stripping}

In the layer stripping process, we only care about the stripping parameter that annihilates the leading second-column entry. However, we can also define the stripping map for any prescribed parameter in $\C$. In this viewpoint, the stripping map is a linear map for any prescribed sequence, and it plays an important role in the backward error analysis.

For $r\ge1$ define the deletion-realignment map
\[
 \mathcal{D}_r(\mathbf c,\mathbf d)
 :=((c_0,\ldots,c_{r-2})^T,(d_1,\ldots,d_{r-1})^T).
\]
For $h\in\C$, define a \emph{stripping map}
\[
 \mathcal{S}_{h,r}X:=\mathcal{D}_r(X\Theta(h)).
\]
For $0\le m\le s$ and
$\bh=(h_0,\ldots,h_{m-1})$, put
\begin{equation}\label{eq:S}
 \mathcal{S}_{\bh}^{(s)}=\mathcal{S}_{h_{m-1},s-m+1}\cdots \mathcal{S}_{h_0,s}:
 \cH_s\longrightarrow\cH_{s-m},
\end{equation}
with the identity map for $m=0$.
If $(\mathbf c,\mathbf d)=X\Theta(h)$, the deleted coordinates are
$\alpha=c_{r-1}$ and $\beta=d_0$.

\begin{lemma}[Unitary completion]\label{lem:unitary}
For every $h\in\C$ and $r\ge1$, the map
$$X\mapsto(\mathcal{S}_{h,r}X,\alpha,\beta)$$ is unitary from
$\cH_r$ to $\cH_{r-1}\oplus\C^2$.
As above, here $\alpha$ and $\beta$ are, respectively, the last entry of the
first column and the first entry of the second column of $X\Theta(h)$.
For $0\le m\le s$ and a prescribed $\bh\in\C^m$, iteration gives a unitary map
\begin{equation}\label{eq:def Q}
 \mathcal Q_{\bh}^{(s)}:\cH_s\longrightarrow
 \cH_{s-m}\oplus\C^m\oplus\C^m,
 \qquad X\longmapsto(\mathcal{S}_{\bh}^{(s)}X,
                  \boldsymbol\alpha,\boldsymbol\beta).
\end{equation}
In particular, $\mathcal{S}_{\bh}^{(s)}(\mathcal{S}_{\bh}^{(s)})^*=\Id$.
\end{lemma}
\begin{proof}
The rotation is unitary, and separating retained and deleted coordinates
is a coordinate permutation. Iteration proves the asserted unitarity.
Taking the first coordinate block of this unitary map gives
$\mathcal{S}_{\bh}^{(s)}(\mathcal{S}_{\bh}^{(s)})^*=\Id$.
\end{proof}

For an input $X\in\cH_s$ and a prescribed vector
$\bh=(h_0,\ldots,h_{m-1})\in\C^m$, with $0\le m\le s$, define
\[
 X^{(0)}=X,\qquad
 X^{(j+1)}=\mathcal{S}_{h_j,s-j}X^{(j)},\qquad 0\le j<m.
\]
For $0\le j<m$, let $(a_{0,j},b_{0,j})$ be the first row of $X^{(j)}$.
The \emph{annihilation equations} for $X$ associated with $\bh$ are
\begin{equation}\label{eq:annihilation}
 b_{0,j}-h_ja_{0,j}=0,\qquad 0\le j<m.
\end{equation}
They are defined without division, even when a leading entry $a_{0,j}$ vanishes. 

\begin{lemma}[Annihilation equations and stripping parameters]\label{lem:annihilation}
Let $X\in\cH_s$, $0\le m\le s$, and $\bh\in\C^m$, and let
$\boldsymbol\beta$ be the last coordinate block defined in
\eqref{eq:def Q}. Then the following are equivalent:
\begin{enumerate}[label=(\roman*)]
  \item The annihilation equations \eqref{eq:annihilation} hold;
  \item $\boldsymbol\beta=0$.
\end{enumerate}
If the leading first-column entry of $X$ is nonzero, then these conditions are also equivalent to
\begin{enumerate}[label=(\roman*),resume]
  \item $\bh$ is the first $m$ layer stripping parameters of $X$.
\end{enumerate}
\end{lemma}
\begin{proof}
The claims are immediate when $m=0$. Otherwise, at each prescribed step,
the deleted second-column coordinate is
\[
 \beta_j=\frac{b_{0,j}-h_ja_{0,j}}{\rho(h_j)},\qquad 0\le j<m.
\]
Since $\rho(h_j)>0$, this proves the first equivalence without any
assumption on the pivots.

Suppose now that $a_{0,0}\ne0$ and the annihilation equations hold.
The first equation gives $h_0=b_{0,0}/a_{0,0}$. For $0\le j<m-1$,
the leading first-column entry at the next step satisfies
\[
 a_{0,j+1}
 =\frac{a_{0,j}+\overline{h_j}b_{0,j}}{\rho(h_j)}
 =\rho(h_j)a_{0,j}.
\]
Induction therefore gives $a_{0,j}\ne0$ and
$h_j=b_{0,j}/a_{0,j}$ for every $0\le j<m$.
Conversely, quotient-defined stripping parameters satisfy all the
annihilation equations by their definition.
\end{proof}

In exact arithmetic, Step~\ref{step:right-input} constructs $G_{I_R}$ by stripping off the parameters $\bg_{I_L}$ from the input $G_I$. The following lemma shows that this process agrees with the $\mathcal{S}_{\bh}^{(s)}$ map defined above, even when the parameters are not the first $m$ layer stripping parameters of $G_I$.

\begin{lemma}[Central coefficient window]\label{lem:window}
For every $X\in\cH_s$ and every prescribed $\bh\in\C^m$, $m\le s$,
\begin{equation}\label{eq:window}
 \mathcal{S}_{\bh}^{(s)}X=\Pi_{s-m}R[\bh]\binom{a^*(z)}{b(z)},
\end{equation}
where $a^*,b$ have coefficient columns $X$.
\end{lemma}
\begin{proof}
One unprojected step is
\[
 \mathcal R_h(a^*,b)=\rho(h)^{-1}
             (a^*+\bar h b,z^{-1}(b-ha^*)).
\]
On coefficient states, $\mathcal{S}_{h,r}=\Pi_{r-1}\mathcal R_h\Pi_r$.
The support identity
\begin{equation}\label{eq:no-reentry}
 \Pi_{r-1}\mathcal R_h(\Id-\Pi_r)=0
\end{equation}
holds because degrees below zero remain negative, and degrees at least
$r$ remain at least $r$ in the first component and $r-1$ in the second.
Removing the intermediate projections using \eqref{eq:no-reentry} gives
\[
 \mathcal{S}_{\bh}^{(s)}X=
 \Pi_{s-m}\mathcal R_{h_{m-1}}\cdots\mathcal R_{h_0}\Pi_sX.
\]
The one-step matrix is $R[h]$, and the reversed product order in
\eqref{eq:R} identifies this expression with \eqref{eq:window}.
\end{proof}

\section{Combining backward perturbations}\label{sec:lift}

The backward error analysis of the recursion builds from the leaf divisions up to the root. At each node, we need to assemble the child perturbation bounds into a parent perturbation bound, and this is the goal of this section.

The first $m$ annihilation equations depend only on the first $m$ rows
of an input. To see this causality directly, after $j$ stripping steps
the leading row depends only on original rows $0,\ldots,j$.
Each step forms rowwise linear combinations and shifts the second
column by one position. Induction gives the claim for every prescribed
parameter vector, including one whose annihilation equations do not vanish.

\begin{lemma}[Adjoint lift]\label{lem:lift}
Let $0\le m\le s$, $\bh\in\C^m$, $\mathcal{S}=\mathcal{S}_{\bh}^{(s)}$, and $\mathcal{V}=\mathcal{S}^*$.
For every $X\in\cH_s$ and $e\in\cH_{s-m}$:
\begin{enumerate}[label=(\roman*)]
\item Adding $\mathcal{V}e$ to $X$ leaves the deleted coordinates
      $\boldsymbol\alpha,\boldsymbol\beta$ from the first $m$ steps
      unchanged. In particular, if $X$ satisfies the annihilation
      equations associated with $\bh$, then $X+\mathcal{V}e$ satisfies the
      same equations.
\item The retained state changes by $e$, with
      \[
       \mathcal{S}\mathcal{V}e=e,\qquad \mathcal{S}(X+\mathcal{V}e)=\mathcal{S}X+e,\qquad \|\mathcal{V}e\|_F=\|e\|_F.
      \]
\end{enumerate}
\end{lemma}
\begin{proof}
Let $\mathcal Q=\mathcal Q_{\bh}^{(s)}$ be the map in
\eqref{eq:def Q}, which is unitary by Lemma~\ref{lem:unitary}, and let
\[
 \pi:\cH_{s-m}\oplus\C^m\oplus\C^m\longrightarrow\cH_{s-m}
\]
be the projection onto the first component. Since $\mathcal{S}=\pi\mathcal Q$
and $\pi^*e=(e,\boldsymbol0,\boldsymbol0)$,
\begin{equation}\label{eq:Q-Ve}
 \mathcal Q\mathcal{V}e=\mathcal Q\mathcal{S}^*e
 =\mathcal Q\mathcal Q^*\pi^*e
 =(e,\boldsymbol0,\boldsymbol0).
\end{equation}
For any $X$, write $\mathcal QX=(\mathcal{S}X,\boldsymbol\alpha,\boldsymbol\beta)$.
By linearity,
\begin{equation}\label{eq:Q-X-Ve}
 \mathcal Q(X+\mathcal{V}e)
 =(\mathcal{S}X,\boldsymbol\alpha,\boldsymbol\beta)
   +(e,\boldsymbol0,\boldsymbol0)
 =(\mathcal{S}X+e,\boldsymbol\alpha,\boldsymbol\beta).
\end{equation}
Thus both deleted-coordinate vectors $\boldsymbol\alpha$, $\boldsymbol\beta$
are unchanged. By Lemma~\ref{lem:annihilation}, the annihilation
equations are equivalent to $\boldsymbol\beta=0$, which proves (i).
Applying $\pi$ to \eqref{eq:Q-Ve} and
\eqref{eq:Q-X-Ve} gives $\mathcal{S}\mathcal{V}e=e$ and $\mathcal{S}(X+\mathcal{V}e)=\mathcal{S}X+e$, respectively.
The norm equality $\|\mathcal{V}e\|_F=\|e\|_F$ follows from the unitarity of
$\mathcal Q$ and \eqref{eq:Q-Ve}. This proves (ii).
\end{proof}

The next lemma is the central step in the backward error analysis. It assembles the child perturbations into a parent perturbation.
We first define some auxiliary quantities.
At an internal node $I$ of length $s$, put $m=\lceil s/2\rceil$ and
define the auxiliary right state and local defect
\begin{equation}\label{eq:defect}
 \widetilde G_{I_R}^{\rm loc}
     =\mathcal{S}_{\widehat\bg_{I_L}}^{(s)}\widehat G_I,
 \qquad H_I=\widehat G_{I_R}-\widetilde G_{I_R}^{\rm loc}.
\end{equation}
Thus the local defect $H_I$ compares two operations with identical prescribed parameters.

\begin{lemma}[Composition of child perturbations]\label{lem:compose}
Consider a completed internal call with input $\widehat G_I$ and
local defect \eqref{eq:defect}. Suppose that the left and right returned
vectors satisfy all their annihilation equations for
$\widehat G_{I_L}+\Delta G_{I_L}$ and
$\widehat G_{I_R}+\Delta G_{I_R}$, respectively.
Set $\mathcal{S}=\mathcal{S}_{\widehat\bg_{I_L}}^{(s)}$, $\mathcal{V}=\mathcal{S}^*$, and $\mathcal{W}=\Id-\mathcal{V}\mathcal{S}$.
The concatenated vector satisfies all its annihilation equations for
$\widehat G_I+\Delta G_I$, where
\begin{equation}\label{eq:composition}
 \Delta G_I=\mathcal{W} \mathcal{E}_m^{(s)}\Delta G_{I_L}
                 +\mathcal{V}(H_I+\Delta G_{I_R}),
\end{equation}
and
\begin{equation}\label{eq:composition-norm}
 \|\Delta G_I\|_F\le
 \bigl(\|\Delta G_{I_L}\|_F^2+\|\Delta G_{I_R}\|_F^2\bigr)^{1/2}
 +\|H_I\|_F.
\end{equation}
If the perturbed parent's leading first-column entry is nonzero,
the vector is its quotient-defined stripping sequence.
\end{lemma}
\begin{proof}
First put $\widetilde X=\widehat G_I+\mathcal{E}_m^{(s)}\Delta G_{I_L}$.
Its first $m$ rows are $\widehat G_{I_L}+\Delta G_{I_L}$, so causality
and the left-child hypothesis imply that $\widetilde X$ satisfies the
annihilation equations associated with $\widehat\bg_{I_L}$.

To match the perturbed right-child input, set
\[
 e=\widehat G_{I_R}+\Delta G_{I_R}-\mathcal{S}\widetilde X.
\]
By Lemma~\ref{lem:lift}(i), $\widetilde X+\mathcal{V}e$ still satisfies these
left annihilation equations. Lemma~\ref{lem:lift}(ii) gives
\[
 \mathcal{S}(\widetilde X+\mathcal{V}e)=\mathcal{S}\widetilde X+e
                 =\widehat G_{I_R}+\Delta G_{I_R},
\]
so the right child's annihilation equations hold as well.
Using the definitions of $e$ and $\widetilde X$, we obtain
\begin{align*}
 \widetilde X+\mathcal{V}e
 &= \widehat G_I+\mathcal{E}_m^{(s)}\Delta G_{I_L} + \mathcal{V}(\widehat G_{I_R}+\Delta G_{I_R}-\mathcal{S}\widehat G_I-\mathcal{S} \mathcal{E}_m^{(s)}\Delta G_{I_L})\\
 &= \widehat G_I+(\Id-\mathcal{V}\mathcal{S})\mathcal{E}_m^{(s)}\Delta G_{I_L}
       +\mathcal{V}(\widehat G_{I_R}-\mathcal{S}\widehat G_I+\Delta G_{I_R})\\
 &= \widehat G_I+\mathcal{W} \mathcal{E}_m^{(s)}\Delta G_{I_L}
       +\mathcal{V}(H_I+\Delta G_{I_R}),
\end{align*}
where the last equality uses $\mathcal{W}=\Id-\mathcal{V}\mathcal{S}$ and
$H_I=\widehat G_{I_R}-\mathcal{S}\widehat G_I$ from \eqref{eq:defect}.
This gives \eqref{eq:composition}. Since $\mathcal{W}\mathcal{V}=0$,
the vectors $\mathcal{W}\mathcal{E}_m^{(s)}\Delta G_{I_L}$ and
$\mathcal{V}\Delta G_{I_R}$ are orthogonal. Moreover,
$\mathcal{E}_m^{(s)}$ and $\mathcal{V}$ are isometries and
$\mathcal{W}$ is an orthogonal projection. Taking the norm of their sum
and then adding $\|\mathcal{V}H_I\|_F=\|H_I\|_F$ proves
\eqref{eq:composition-norm}.
The final claim follows from Lemma~\ref{lem:annihilation}. This construction
uses linear annihilation equations even if a child has a zero auxiliary
pivot; the nonzero initial pivot is needed only for the quotient interpretation.
\end{proof}

In \eqref{eq:composition-norm}, each child perturbation enters with
coefficient one. For a completed run with backward-stable leaf divisions,
repeated application of Lemma~\ref{lem:compose} therefore constructs a backward perturbation bound for the whole sequence $\widehat\bg$ by the sum of the local defects $H_I$ and leaf division residuals.
Lemma~\ref{lem:backward} gives more precise estimates for this construction. The remaining ingredients are bounds on the local defects $H_I$, which we derive in Section~\ref{sec:local}.

\section{Bounds on local defects}\label{sec:local}

We bound the errors in the stored matrix products and in their application
to node inputs. Alongside total errors, we track off-diagonal product
errors and second-column defects with bounds proportional to the parameter
and second-column norms. This dependence is needed for a relative error
bound when the exact parameter vector is small; total error bounds alone
would only give an absolute error estimate.

Polynomial products and their fixed-size sums are evaluated by
zero-padded radix-two FFTs. For coefficient vectors of length at most
$s\ge1$, the transform length $N$ is a power of two with
$2s-1\le N\le Cs$, and the twiddle factors have absolute errors at
most $Cu$. Each matrix output entry uses its usual scalar convolutions;
there is no mixing of distinct matrix entries in the arithmetic routine.
Write $\ell_s=1+\log_2s$.
The following lemma gives the convolution error bounds used for both
matrix products and their application to node inputs.

\begin{lemma}[FFT convolution error]\label{lem:fft}
Under Assumption~\ref{ass:fft}, let $s\ge1$ be an integer and let $\mathbf x,\mathbf y$
be coefficient vectors of length at most $s$, with associated polynomials
$x(z),y(z)$. Let
$\widetilde{\mathbf e}=\fl(\mathbf x*\mathbf y)-\mathbf x*\mathbf y$,
and let $\widetilde e(z)$ denote its
associated polynomial. If $su\le c$, then
\begin{equation}\label{eq:fft-mixed}
 \|\widetilde{\mathbf e}\|_2
 \le C_1\ell_su\bigl(\|x(z)\|_{L^\infty}\|\mathbf y\|_2
                  +\|\mathbf x\|_2\|y(z)\|_{L^\infty}\bigr).
\end{equation}
In particular,
\begin{equation}\label{eq:fft}
 \|\widetilde{\mathbf e}\|_2
 \le C_2\sqrt{s}\ell_su\|\mathbf x\|_2\|\mathbf y\|_2
 \le C_3su\|\mathbf x\|_2\|\mathbf y\|_2,
\end{equation}
and
\begin{equation}\label{eq:fft-sup}
 \|\widetilde e(z)\|_{L^\infty}
 \le C_4\sqrt{s}\ell_su\|x(z)\|_{L^\infty}\|y(z)\|_{L^\infty}.
\end{equation}
For a fixed-size sum of convolutions, the error is bounded by the sum
of the corresponding right-hand sides, after adjusting the constants.
\end{lemma}
\begin{proof}
Let $F_N$ be the unnormalized DFT matrix. With $\mathbf x,\mathbf y$ zero-padded
to length $N$, let $\mathbf f=F_N\mathbf x$, $\mathbf g=F_N\mathbf y$ be the exact
transforms, and write $\widehat{\mathbf f}=\mathbf f+\Delta\mathbf f$,
$\widehat{\mathbf g}=\mathbf g+\Delta\mathbf g$ for their computed
values. The FFT bound in~\cite[Theorem 24.2]{Higham} gives
$\|\Delta\mathbf f\|_2\le C\ell_su\sqrt N\|\mathbf x\|_2$ and the
corresponding bound for $\Delta\mathbf g$. The first-order product error
is bounded using
$\|\Delta\mathbf f\odot\mathbf g\|_2
\le\|\Delta\mathbf f\|_2\|\mathbf g\|_{\ell^\infty}$ and
$\|\mathbf g\|_{\ell^\infty}\le\|y(z)\|_{L^\infty}$; here $\odot$
denotes componentwise multiplication. The quadratic term is bounded by
$\|\Delta\mathbf f\|_2\|\Delta\mathbf g\|_2$.
Multiplication by $F_N^{-1}$ contributes the factor $N^{-1/2}$.
Pointwise multiplication and inverse FFT rounding obey the same bounds,
so
\begin{align*}
 \|\widetilde{\mathbf e}\|_2
 &\le C\ell_su\bigl(\|x(z)\|_{L^\infty}\|\mathbf y\|_2
                  +\|\mathbf x\|_2\|y(z)\|_{L^\infty}\bigr)\\
 &\quad+C'\sqrt{s}\ell_s^2u^2\|\mathbf x\|_2\|\mathbf y\|_2.
\end{align*}
Since $\sqrt{s}\ell_su\le C''su$ and
$\|\mathbf x\|_2\le\|x(z)\|_{L^\infty}$, the quadratic term is absorbed
into the first term when $su\le c$. This proves \eqref{eq:fft-mixed}.
The bounds $\|x(z)\|_{L^\infty}\le\sqrt{s}\|\mathbf x\|_2$ and
$\ell_s\le C\sqrt{s}$ give \eqref{eq:fft}.
The error polynomial has at most $N=O(s)$ coefficient positions, so
$\|\widetilde e(z)\|_{L^\infty}\le C\sqrt{s}\|\widetilde{\mathbf e}\|_2$;
together with $\|\mathbf x\|_2\le\|x(z)\|_{L^\infty}$, this gives
\eqref{eq:fft-sup}. For a fixed-size sum, coefficientwise addition
rounding is bounded by $Cu$ times the sum of the coefficient norms
of its computed summands, and is absorbed into these bounds.
\end{proof}

For a coefficient pair $X\in\mathcal H_s$, the notation $(X)_b$ selects its second
column. 
For a $2\times2$ matrix $Y$, we index rows and columns by $0,1$, so that $Y = \left(\begin{smallmatrix} 
Y_{00}&Y_{01}\\Y_{10}&Y_{11}
\end{smallmatrix}\right)$. We use $\diag$ and $\off$ to select the diagonal and
off-diagonal entries
\[
\diag\begin{pmatrix}
  Y_{00}&Y_{01}\\Y_{10}&Y_{11}
\end{pmatrix} := \begin{pmatrix}
  Y_{00}&0\\0&Y_{11}
\end{pmatrix},\qquad
\off\begin{pmatrix}
  Y_{00}&Y_{01}\\Y_{10}&Y_{11}
\end{pmatrix} := \begin{pmatrix}
  0&Y_{01}\\Y_{10}&0
\end{pmatrix}.
\]
The notation $\diag$ is used analogously for square matrices of any size.
For $2\times2$ matrices $Y$ and $Z$, multiplication satisfies
\[
 \off(YZ)=(\diag Y)(\off Z)+(\off Y)(\diag Z).
\]
Every exact block in \eqref{eq:tilde-blocks} therefore obeys
\begin{equation}\label{eq:odd-exact}
 \|\diag\widetilde Q_I\|_\infty\le1,\qquad
 \|\off\widetilde Q_I\|_\infty
 \le\sum_{j\in I}|\widehat\gamma_j|
 \le\sqrt{s}\|\widehat\bg_I\|_2.
\end{equation}
The first inequality follows from pointwise unitarity; the second
follows by induction from the multiplication identity and
$|h|/\rho(h)\le|h|$. All blocks here have at most $s+1$ coefficient
positions. For any such matrix polynomial $Y$,
$\|Y\|_\infty\le\sqrt{s+1}\|Y\|_{2,F}$.

Recall that $\widetilde Q_I = Q[\widehat\bg_I]$ is the exact product. $\widehat Q_I$ is the product computed by divide-and-conquer and FFT in floating-point arithmetic, and the next lemma bounds its error. This lemma is essentially~\cite[Lemma 5.8]{ni2025inverse}, but with a tighter bound.

\begin{lemma}[Product error]\label{lem:product}
Under Assumption~\ref{ass:fft}, suppose $nu\le c$.
For every completed stored block of length $s\le n$,
\begin{equation}\label{eq:product-total}
 \|\widehat Q_I-\widetilde Q_I\|_\infty\le Csu.
\end{equation}
If $M\ge0$ and $\|\widehat\bg_I\|_2\le M$, then
\begin{equation}\label{eq:product-odd}
 \|\off(\widehat Q_I-\widetilde Q_I)\|_\infty
 \le Cs^{3/2}uM.
\end{equation}
Both bounds also hold with $Q$ replaced by $R$.
\end{lemma}
\begin{proof}
The errors in a normalized elementary factor are at most $Cu$ in total
and $Cu|\widehat\gamma_j|$ off the diagonal. These bounds are uniform
in the parameter, since $1/\rho(h)$ and $|h|/\rho(h)$ are at most one.
At a merge, set $\widetilde E_J=\widehat Q_J-\widetilde Q_J$ for
$J=I,I_L,I_R$. The error identity is
\begin{equation}\label{eq:product-expand}
 \widetilde E_I=
 \widetilde E_{I_L}\widetilde Q_{I_R}
 +\widetilde Q_{I_L}\widetilde E_{I_R}
 +\widetilde E_{I_L}\widetilde E_{I_R}+\widetilde F_I,
\end{equation}
where $\widetilde F_I$ is the current FFT multiplication error.
Although only two scalar entries are computed, reconstruction of the
other two entries preserves this identity: the product of two matrices
of form \eqref{eq:eta-xi} has the same form. Reconstruction multiplies
the norm of the scalar-entry error by at most $\sqrt2$.

Pointwise unitarity gives
$\|\widetilde E_{I_L}\widetilde Q_{I_R}\|_\infty
=\|\widetilde E_{I_L}\|_\infty$ and the analogous right identity.
Suppose the stored child blocks have $L^\infty$ norm at most two;
we verify this bound in the induction below. Their coefficient norms
are then bounded as well, since $\|Y\|_{2,F}\le\sqrt2\|Y\|_\infty$.
Lemma~\ref{lem:fft}, through \eqref{eq:fft-mixed} and
\eqref{eq:fft-sup}, gives
$\|\widetilde F_I\|_{2,F}\le C\ell_su$ and
$\|\widetilde F_I\|_\infty\le C'\sqrt{s}\ell_su$.
If $f_su$ bounds the total $L^\infty$ error, \eqref{eq:product-expand}
therefore gives, with $m=\lceil s/2\rceil$ and $v=s-m$,
\begin{equation}\label{eq:f-rec}
 f_s\le f_m+f_v+f_mf_vu+C\sqrt{s}\ell_s.
\end{equation}
To prove $f_s\le As$, sum this recurrence over the subtree, using the
inductive bounds $f_r\le Ar$ for strict descendants. For each dyadic
size range $[2^j,2^{j+1})$, the number of nodes is $O(s/2^j)$:
nodes in this range have only a bounded number of ancestors in the
same range, and the total lengths at each resulting layer are at most $s$.
Thus the fresh errors sum to
$Cs\sum_{j\ge0}(j+1)2^{-j/2}$, and the quadratic terms sum to
at most $C'A^2s^2u$. Including the $s$ leaf errors gives
$f_s\le C_1s+C_2A^2s^2u\le As$ after first fixing $A$ and then
making $c$ small enough. This also gives
$\|\widehat Q_I\|_\infty\le1+Asu\le2$, closing the induction.

For $s\ge2$, balanced splitting gives $m,v\in[s/3,2s/3]$. Hence,
for each fixed $a>1$,
\begin{equation}\label{eq:split-gap}
 m^a+v^a\le\kappa_a s^a,\qquad
 \kappa_a=(1/3)^a+(2/3)^a<1.
\end{equation}
For the off-diagonal $L^\infty$ error, let $o_suM$ be a bound.
The diagonal part of a previous error times an exact off-diagonal
block contributes $C\sqrt{s}(f_m+f_v)uM$, by \eqref{eq:odd-exact}.
Previous off-diagonal errors are multiplied by exact diagonal blocks
of norm at most one. Every scalar convolution in an off-diagonal
output has an off-diagonal input, bounded by
$C\sqrt{s}M+(o_m+o_v)uM$ in both $L^2$ and $L^\infty$.
Estimate \eqref{eq:fft-sup} applied to these scalar convolutions yields
\begin{align}\label{eq:o-rec}
 o_s\le{}&o_m+o_v+C_1\sqrt{s}(f_m+f_v)+C_2s\ell_s\notag\\
 &+C_3(f_mo_v+f_vo_m)u
       +C_4\sqrt{s}\ell_s(o_m+o_v)u.
\end{align}
With $f_r\le Ar$ and $\ell_s\le C\sqrt{s}$, choose
$o_s=A_os^{3/2}$. The child terms leave a gap
$(1-\kappa_{3/2})A_os^{3/2}$ by \eqref{eq:split-gap}.
The new first-order terms are at most $C'(A+1)s^{3/2}$, and the
remaining terms are at most $C''(A+1)A_os^{5/2}u$.
Choosing $A_o$ large enough for the leaf and first-order errors, and
then decreasing $c$, proves \eqref{eq:product-odd}.
When $M=0$, every off-diagonal quantity
is exactly zero, giving the assertion directly.
Finally, \eqref{eq:R} preserves the $L^\infty$ norm and the
diagonal/off-diagonal split, which proves the assertions for $R$.
\end{proof}

The next lemma bounds the local defect $H_I$.

\begin{lemma}[Local defect bounds]\label{lem:application}
Under Assumption~\ref{ass:fft}, suppose $nu\le c$, and consider
an executed Step~\ref{step:right-input} at a node $I$ of length $s\le n$.
Its defect \eqref{eq:defect} satisfies
\begin{equation}\label{eq:local-total}
 \|H_I\|_F\le C su\|\widehat G_I\|_F.
\end{equation}
If in addition $\|\widehat G_I\|_F\le2$ and
$\|\widehat\bg_{I_L}\|_2\le M$, then
\begin{equation}\label{eq:local-odd}
 \|(H_I)_b\|_2\le Cu\bigl(s^{3/2}M+
                                 s\|\widehat\bb_I\|_2\bigr).
\end{equation}
\end{lemma}
\begin{proof}
Set $\widetilde E=\widehat R_{I_L}-\widetilde R_{I_L}$ and let
$\widetilde f$ be the application-rounding error after projection.
Lemma~\ref{lem:window} gives the exact decomposition
\begin{equation}\label{eq:defect-expand}
 H_I=\Pi_{s-m}\widetilde E
                \binom{\widehat a_I^*}{\widehat b_I}+\widetilde f.
\end{equation}
The multiplier bound and Lemma~\ref{lem:product} give
$\|\widetilde E\|_\infty\le Csu$.
The stored block has bounded $L^2$ norm, so \eqref{eq:fft} gives
$\|\widetilde f\|_F\le Csu\|\widehat G_I\|_F$.
This proves \eqref{eq:local-total}.

In the second channel the product in \eqref{eq:defect-expand} is
{$\widetilde E_{10}\widehat a_I^*+
 \widetilde E_{11}\widehat b_I$.}
The two product bounds give respectively
$Cs^{3/2}uM$ and $Csu\|\widehat\bb_I\|_2$.
Moreover,
{
\[
 \|\widehat R_{I_L,10}\|_{L^2}
       \le C(\sqrt{s}+s^{3/2}u)M\le C'\sqrt{s}M,
 \qquad \|\widehat R_{I_L,11}\|_{L^2}\le C.
\]
}
Thus the application FFT error in this column is at most
$Csu(\sqrt{s}M+\|\widehat\bb_I\|_2)$, which is dominated by
\eqref{eq:local-odd}. Coefficient projection has norm one.
\end{proof}
\begin{remark}\label{rmk:compare}
\emergencystretch=1em
  We may compare this lemma with~\cite[Lemma 5.9]{ni2025inverse}. In our notation,~\cite[Lemma 5.9]{ni2025inverse} bounds $\widehat G_{I_R}-\mathcal S_{\widetilde\bg_{I_L}}^{(s)}\widehat G_I$, where $\widetilde\bg_{I_L}$ is the exact layer stripping sequence of $\widehat G_{I_L}$. The bounds for $H_I = \widehat G_{I_R}-\mathcal S_{\widehat\bg_{I_L}}^{(s)}\widehat G_I$ are similar, but~\cite[Lemma 5.9]{ni2025inverse} also needs to bound $\mathcal S_{\widehat\bg_{I_L}}^{(s)}\widehat G_I - \mathcal S_{\widetilde\bg_{I_L}}^{(s)}\widehat G_I$, which inevitably involves the forward error $\norm{\widehat\bg_{I_L} - \widetilde\bg_{I_L}}$, breaking the purpose of pure backward stability analysis.
\end{remark}

\section{Backward stability of INLFFT}\label{sec:global}

In this section, we combine the local defect bounds of Section~\ref{sec:local} with the composition of child perturbations in Section~\ref{sec:lift} to obtain a global backward stability result for the INLFFT algorithm.
Backward stability here refers to the extension of layer stripping to
arbitrary coefficient pairs described in Remark~\ref{rmk:extended-stripping}.
The perturbed input satisfies the required annihilation equations but need
not be an admissible NLFT pair satisfying \eqref{eq:input}.

\begin{figure}[H]
\centering
\begin{tikzpicture}[
  every node/.style={font=\small},
  call/.style={draw,rounded corners=2pt,align=center,
               minimum width=1.8cm,inner sep=5pt},
  completed/.style={call,draw=green!40!black,fill=green!16},
  current/.style={call,draw=orange!70!black,fill=orange!25,thick},
  ancestor/.style={call,fill=black!8},
  pending/.style={call,draw=black!45,dashed,fill=white},
  edge/.style={->,semithick},
  dependency/.style={->,dashed,semithick}]
\node[ancestor] (root) at (0,0)
  {$[0,4)$\\active ancestor\\Step~\ref{step:right-input} done};
\node[completed] (left) at (-3.1,-1.9)
  {$[0,2)$\\returned\\Step~\ref{step:right-input} done};
\node[current] (right) at (3.1,-1.9)
  {$[2,4)$\\paused on entry\\input formed};
\node[completed] (leaf0) at (-4.7,-3.9)
  {$[0,1)$\\$\widehat\gamma_0$ computed\\returned};
\node[completed] (leaf1) at (-1.55,-3.9)
  {$[1,2)$\\$\widehat\gamma_1$ computed\\returned};
\node[pending] (leaf2) at (1.55,-3.9)
  {$[2,3)$\\input not formed};
\node[pending] (leaf3) at (4.7,-3.9)
  {$[3,4)$\\input not formed};
\draw[edge] (root) -- (left);
\draw[edge] (root) -- (right);
\draw[edge] (left) -- (leaf0);
\draw[edge] (left) -- (leaf1);
\draw[edge,draw=black!45] (right) -- (leaf2);
\draw[edge,draw=black!45] (right) -- (leaf3);
\draw[dependency] (left.east) --
  node[above,align=center,font=\footnotesize]
       {Step~\ref{step:right-input} at $[0,4)$\\formed $\widehat G_{[2,4)}$} (right.west);
\end{tikzpicture}
\caption{A pause for $n=4$ on entry to $[2,4)$, before its left-child input is
formed, illustrating Lemma~\ref{lem:nodes}. Green nodes have returned;
the orange node is the current call, the grey root is an active
ancestor, and the white nodes have not been entered. Only
$\widehat\gamma_0$ and $\widehat\gamma_1$ have been computed, so $k=2$.
The inputs $\widehat G_I$ formed by this pause are exactly those for
$I\in\{[0,4),[0,2),[0,1),[1,2),[2,4)\}$.
Step~\ref{step:right-input} has been completed exactly at $J=[0,2)$ and $J=[0,4)$,
forming the inputs for $[1,2)$ and $[2,4)$, respectively.
Thus the lemma's defect bounds apply to $H_{[0,2)}$ and $H_{[0,4)}$,
even though the root call has not yet returned.}
\label{fig:paused-recursion}
\end{figure}
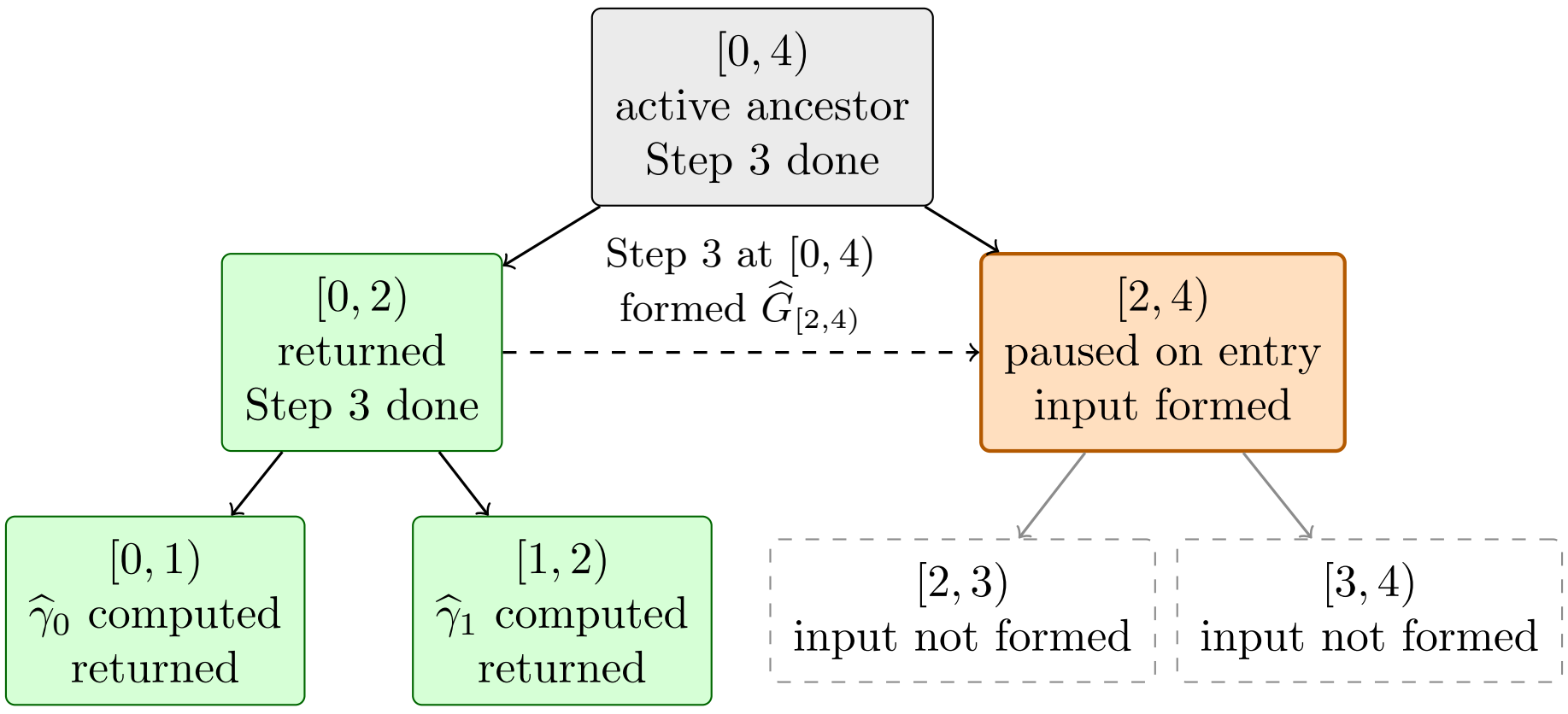

The next bounds apply at any pause in the computation. An illustration is given in Figure~\ref{fig:paused-recursion}.

\begin{lemma}[Bounds on computed node inputs]\label{lem:nodes}
Under Assumption~\ref{ass:fft}, suppose $nu\le c$ and
$\|G_0\|_F=1$. Pause the recursion at any node, and let $k$ be the
number of leaf divisions already completed.
Suppose all these divisions were defined.
For every node input $\widehat G_I$ formed by the pause and every
Step~\ref{step:right-input} at a node $J$ completed by the pause, respectively, we have
\begin{equation}\label{eq:node-bounds}
 \|\widehat G_I\|_F\le2,\qquad \|H_J\|_F\le C|J|u.
\end{equation}
Let $\widehat\bg^{(k)} = (\widehat\gamma_0, \ldots, \widehat\gamma_{k-1})^T$, and set
\[
 M=\max\{B,\|\widehat\bg^{(k)}\|_2\}.
\]
Then the same inputs and completed Step~\ref{step:right-input} operations also satisfy
\begin{equation}\label{eq:node-columns}
 \|\widehat\bb_I\|_2\le C\sqrt n M,\qquad
 \|(H_J)_b\|_2\le C\bigl(|J|^{3/2}+\sqrt n\,|J|\bigr)uM.
\end{equation}
\end{lemma}

\begin{proof}
A left edge applies the projection $\mathcal{P}_m^{(s)}$, so
$\|\widehat G_{I_L}\|_F\le\|\widehat G_I\|_F$.
For a right edge from a node $I$ of length $s$, the defect definition
\eqref{eq:defect} gives
\[
 \widehat G_{I_R}=\mathcal{S}\widehat G_I+H_I,
 \qquad \mathcal{S}=\mathcal{S}_{\widehat\bg_{I_L}}^{(s)}.
\]
Here $\mathcal{S}$ uses the computed parameters but applies the stripping steps
in exact arithmetic. Lemma~\ref{lem:unitary} gives
$\|\mathcal{S}X\|_F\le\|X\|_F$ for every $X$.
Together with \eqref{eq:local-total}, it yields
\begin{align*}
 \|\widehat G_{I_R}\|_F
 &\le\|\mathcal{S}\widehat G_I\|_F+\|H_I\|_F\\
 &\le\|\widehat G_I\|_F+Csu\|\widehat G_I\|_F\\
 &=(1+Csu)\|\widehat G_I\|_F.
\end{align*}
Along a path from the root, balanced splitting implies
\begin{equation}\label{eq:path-sums}
 \sum_{s\text{ on a path},\ s\ge2}s^a\le C_a n^a
 \quad(a>0).
\end{equation}
Indeed each child has size at most $2s/3$ until size one.
The product of the norm-growth factors is at most
$\exp(Cnu)\le2$.
Substitution into \eqref{eq:local-total} gives the total defect bound
in \eqref{eq:node-bounds}.

Every left parameter block used by a completed Step~\ref{step:right-input} is contained in
$\widehat\bg^{(k)}$, so its Euclidean norm is at most $M$.
For the second column, the exact stripping map has diagonal channel
norms at most one and off-diagonal channel norms at most $\sqrt{s}M$,
by \eqref{eq:odd-exact} and \eqref{eq:window}. Thus on a right edge,
with $r_I=\|\widehat\bb_I\|_2$,
\[
 r_{I_R}\le(1+Csu)r_I+C\sqrt{s}M+Cs^{3/2}uM.
\]
A left edge decreases $r_I$. Iteration, \eqref{eq:path-sums}, and
$nu\le c$ give
$r_I\le C(B+\sqrt n M+n^{3/2}uM)\le C'\sqrt n M$.
Substitution into \eqref{eq:local-odd} gives the second-column defect
bound in \eqref{eq:node-columns}.
\end{proof}

Now we are ready to prove the backward stability result given that the division-by-zero errors never occur in the completed run of the INLFFT algorithm. We will rule out the division-by-zero errors in Section~\ref{sec:closure}.

\begin{lemma}[Backward error for a completed run]\label{lem:backward}
Under Assumption~\ref{ass:fft}, let $\|G_0\|_F=1$ and suppose
$nu\le c$. Suppose the recursion completes with defined divisions,
and set
\[
 M=\max\{B,\|\widehat\bg\|_2\}.
\]
Then there is an auxiliary input $\widetilde G_0=G_0+\Delta G_0$, with
$\Delta G_0=(\Delta\ba_0,\Delta\bb_0)$, satisfying all
the annihilation equations of $\widehat\bg$, with
\begin{equation}\label{eq:backward}
 \|\Delta G_0\|_F\le Cnu,\qquad
 \|\Delta\bb_0\|_2\le Cn^{3/2}uM.
\end{equation}
The first bound is independent of $M$. If the leading first-column
entry of $\widetilde G_0$ is nonzero, $\widehat\bg$ is its exact
quotient-defined stripping sequence.
\end{lemma}
\begin{proof}
At a leaf, $\widehat h=\fl(\widehat b/\widehat a)$ is made exact
by changing only the second entry to $\widehat a\widehat h$.
The division residual is at most $Cu|\widehat b|$. This is at most
$Cu$ in total and $C\sqrt n uM$ in the second channel, by
Lemma~\ref{lem:nodes} with $k=n$. Apply \eqref{eq:composition} from the leaves
to the root. With $n$ fixed, let $t_su$ bound a size-$s$ subtree's
total perturbation, and put $m=\lceil s/2\rceil$ at an internal node.
The estimates in \eqref{eq:node-bounds} give
\begin{equation}\label{eq:t-rec}
 t_1\le C,\qquad
 t_s\le\bigl(t_m^2+t_{s-m}^2\bigr)^{1/2}+Cs.
\end{equation}
Here the square sum comes from \eqref{eq:composition-norm}.
By \eqref{eq:split-gap} with $a=2$, the majorant $t_s=As$ leaves
a gap $(1-\sqrt{\kappa_2})As$, which absorbs $Cs$ when $A$ is
sufficiently large. Thus $t_s\le As$.
At $s=n$, this proves the first bound in \eqref{eq:backward}.

For the second channel, take $\mathcal{S},\mathcal{V},\mathcal{W}$ from Lemma~\ref{lem:compose}
at a node of length $s$, with $m=\lceil s/2\rceil$.
For fixed prescribed parameters, $\mathcal{S}:\cH_s\to\cH_{s-m}$ is linear.
Define its $a/b$ blocks by
\[
 \mathcal{S}(\ba,\bb)
 =\bigl(\mathcal{S}_{aa}\ba+\mathcal{S}_{ab}\bb,\;
         \mathcal{S}_{ba}\ba+\mathcal{S}_{bb}\bb\bigr),
 \qquad (\ba,\bb)\in\cH_s.
\]
The first subscript denotes the output column and the second the input
column. Each block $\mathcal{S}_{xy}$, $x,y\in\{a,b\}$, is represented by an
$(s-m)\times s$ matrix and includes the deletion-realignment operations.
The blocks of $\mathcal{V}$ and $\mathcal{W}$ are defined analogously; their matrix sizes are
$s\times(s-m)$ and $s\times s$, respectively. With $g=\sqrt{s}M$,
\begin{equation}\label{eq:channel-operators}
 \|\mathcal{S}_{bb}\|,\|\mathcal{V}_{bb}\|,\|\mathcal{W}_{bb}\|\le1,\qquad
 \|\mathcal{S}_{ab}\|,\|\mathcal{S}_{ba}\|,\|\mathcal{V}_{ab}\|,\|\mathcal{V}_{ba}\|\le g,
 \qquad\|\mathcal{W}_{ba}\|\le2g.
\end{equation}
The bounds for $\mathcal{S}$ follow from \eqref{eq:window} and
\eqref{eq:odd-exact}; those for $\mathcal{V}$ follow by adjoints.
The diagonal block of the orthogonal projection $\mathcal{W}$ has norm at most
one, and $\mathcal{W}_{ba}=-(\mathcal{V}_{ba}\mathcal{S}_{aa}+\mathcal{V}_{bb}\mathcal{S}_{ba})$ proves its other bound.

To combine the second-column errors, first apply the lifts to the
pure second-column parts of the child perturbations:
\[
 \mathcal{W}\mathcal{E}_m^{(s)}(0,\Delta\bb_{I_L})
       +\mathcal{V}(0,\Delta\bb_{I_R}).
\]
These two coefficient pairs are orthogonal because
$\mathcal{W}\mathcal{V}=0$. Their sum has Frobenius norm at most
$\bigl(\|\Delta\bb_{I_L}\|_2^2+
\|\Delta\bb_{I_R}\|_2^2\bigr)^{1/2}$, and projecting it onto the
second column only decreases its norm. Thus no orthogonality of the
projected columns themselves is needed.

For $M>0$, let $j_suM$ bound the second column of a size-$s$ subtree
perturbation, still with $n$ fixed. The first-column contributions in
\eqref{eq:composition} are at most
$C\sqrt{s}(2t_m+t_{s-m}+s)uM$ by \eqref{eq:channel-operators}.
Using $t_r\le Ar$ and \eqref{eq:node-columns} gives
\begin{align}\label{eq:j-rec}
 j_1&\le C_0\sqrt n,\notag\\
 j_s&\le\bigl(j_m^2+j_{s-m}^2\bigr)^{1/2}
                 +C_1\bigl(s^{3/2}+\sqrt n\,s\bigr).
\end{align}
To close this recurrence with $j_s\le A_j(s^{3/2}+\sqrt n\,s)$,
put $v=s-m$ and
$\vartheta=\max\{\sqrt{\kappa_3},\sqrt{\kappa_2}\}<1$.
The Euclidean triangle inequality and
\eqref{eq:split-gap} give
\[
 \bigl(j_m^2+j_v^2\bigr)^{1/2}
 \le A_j\sqrt{m^3+v^3}+A_j\sqrt n\sqrt{m^2+v^2}
 \le\vartheta A_j(s^{3/2}+\sqrt n\,s).
\]
A sufficiently large $A_j$ absorbs the new term and covers the leaf
bound. At the root this yields $j_n\le2A_jn^{3/2}$.
When $M=0$, all second-column
perturbations are zero directly. Exactness for a nonzero initial pivot
follows from Lemma~\ref{lem:annihilation}.
\end{proof}

\section{Well-conditioning of the inverse NLFT problem}\label{sec:root}

In this section, we will establish the well-conditioning of the inverse NLFT problem when the input $a_0^*$ has no zeros in the closed unit disc. The argument is based on a triangular-system formulation developed in~\cite{ni2026fast,ni2025inverse}, using the theory of matrices with displacement structure. Many of the quantities estimated below also appear in~\cite[Section~5]{ni2025inverse}; here we obtain sharper bounds by retaining their joint Gram structure and comparing the relative triangular factors directly.

\newcommand{\bx}{\mathbf{x}}
For $\bx\in\C^s$ let $\Tmat_s(\bx)$ be the lower triangular Toeplitz
matrix with first column $\bx$. For a coefficient generator
$X=(\ba,\bb)\in\cH_s$, set
\begin{equation}\label{eq:gram}
 K_s(X)=\Tmat_s(\ba)\Tmat_s(\ba)^*
                       +\Tmat_s(\bb)\Tmat_s(\bb)^*.
\end{equation}
If the leading entry $a_0$ is nonzero, $K_s(X)$ is positive definite.
Write $K_s(X)=L_XD_XL_X^*$, where $L_X$ is unit lower triangular and
$D_X$ is positive diagonal.

\begin{lemma}[Triangular identity for coefficient generators]\label{lem:triangular}
Let $X=(\ba,\bb)\in\cH_s$ have $a_0\ne0$, and let $\bh$ be its
exact stripping sequence. Then
\begin{equation}\label{eq:triangular}
 L_X\bh=\bb/a_0.
\end{equation}
\end{lemma}
\begin{proof}
The algebraic induction in~\cite[Lemma 5.2]{ni2025inverse} applies to
arbitrary coefficient pairs with $a_0>0$: it uses neither outerness nor
the normalization $|a|^2+|b|^2=1$.
For complex $a_0\ne0$, multiplying both columns of $X$ by a common unit
scalar makes $a_0$ positive and leaves $K_s(X)$, $\bh$, and $\bb/a_0$
unchanged.
All required pivots are nonzero by \eqref{eq:pivot-growth}.
\end{proof}

Write $K=K_n(G_0)=LDL^*$ for the original input, and set
$\alpha=\eta(2-\eta)$. Define the $n\times2n$ matrix
$\mathsf A=[\Tmat_n(\ba_0)\ \Tmat_n(\bb_0)]$, so $K=\mathsf A\mathsf A^*$.
The joint multiplication map $(f,g)\mapsto a_0^*f+b_0g$, followed by
coefficient projection, is a contraction by pointwise Cauchy--Schwarz
and \eqref{eq:input}. Thus $\|\mathsf A\|\le1$.
The lower bound from~\cite[Lemma 5.4]{ni2025inverse} and the maximum
principle then give
\begin{equation}\label{eq:conditioning}
 \alpha\Id\preceq K\preceq\Id,\qquad
 \|L\|,\|L^{-1}\|\le\alpha^{-1/2},\qquad
 a_{0,0}\ge\sqrt\alpha\ge\sqrt\eta.
\end{equation}
For the first-coefficient bound, $1/a_0^*$ is holomorphic in a
neighborhood of the closed unit disc, and \eqref{eq:input} gives
\[
 a_{0,0}^{-1}=|1/a_0^*(0)|
 \le\|1/a_0^*\|_{L^\infty(\T)}\le\alpha^{-1/2}.
\]
Let $K=UU^*$ be its positive-diagonal lower triangular Cholesky
factorization, and put $D_U=\diag U$, so $L=UD_U^{-1}$.
We have $\|U\|\le1$ and $\|U^{-1}\|\le\alpha^{-1/2}$.
Moreover, the diagonal formula in~\cite[Eq.~(52)]{ni2025inverse} gives
$U_{jj}=a_{0,0}\prod_{r=0}^j\rho(\gamma_r)\ge a_{0,0}$ for
$0\le j<n$; this also includes the final rotation at the last leaf.
These bounds imply the estimates for $L$ in \eqref{eq:conditioning}.

The input and parameter norms satisfy
\begin{equation}\label{eq:gamma-B}
 B\le\|\bg\|_2\le\eta^{-1/2}B.
\end{equation}
This sharpens the comparison implied by~\cite[Lemma~5.4]{ni2025inverse}.
For the lower bound, Lemma~\ref{lem:triangular} gives
$\bb_0=a_{0,0}UD_U^{-1}\bg$, and
$\|U\|\le1$ and $\|a_{0,0}D_U^{-1}\|\le1$ imply
$B\le\|\bg\|_2$.
For the upper bound, we use the identity $a_{0,0}^2=\prod_j(1+|\gamma_j|^2)^{-1}$, which follows from setting $z=0$ in \eqref{eq:defn nlft}. Then the mean-value formula for the outer polynomial $a_0^*$ and Jensen's
inequality give
\begin{align*}
 \|\bg\|_2^2
 &\le\prod_{j=0}^{n-1}(1+|\gamma_j|^2)-1
   =a_{0,0}^{-2}-1=\exp\!\left(\int_\T\log|a_0^*(z)|^{-2}\right)-1\\
   &\le\int_\T\bigl(|a_0^*(z)|^{-2}-1\bigr)=\int_\T\frac{|b_0(z)|^2}{|a_0^*(z)|^2}
   \le\alpha^{-1}B^2\le\eta^{-1}B^2.
\end{align*}

The following lemma establishes the well-conditioning of the inverse NLFT problem. 

\begin{lemma}[Well-conditioning of inverse NLFT]\label{lem:root}
{
Let $G_0$ satisfy Theorem~\ref{thm:main}'s input assumptions.
Let $\widetilde G_0=(\widetilde\ba_0,\widetilde\bb_0)
=G_0+\Delta G_0$, where $\Delta G_0=(\Delta\ba_0,\Delta\bb_0)$.
There are absolute constants $c,C_1,C_2>0$ such that, if
\begin{equation}\label{eq:root-hyp}
 \sqrt n\,\eta^{-1/2}\|\Delta G_0\|_F\le c,
\end{equation}
the leading first-column entry of $\widetilde G_0$ is nonzero, and its
exact stripping sequence $\widetilde\bg$ satisfies
\begin{equation}\label{eq:root-forward}
 \|\widetilde\bg-\bg\|_2
 \le C_1\sqrt n\,\eta^{-1}\|\bg\|_2\|\Delta G_0\|_F
       +C_2\eta^{-1}\|\Delta\bb_0\|_2.
\end{equation}
}
\end{lemma}
\begin{proof}
First, \eqref{eq:root-hyp} and \eqref{eq:conditioning} give
\[
 |\widetilde a_{0,0}|\ge a_{0,0}-\|\Delta G_0\|_F
                   \ge a_{0,0}/2\ge\sqrt\alpha/2,
\]
so the exact stripping sequence of $\widetilde G_0$ is well defined
by \eqref{eq:pivot-growth}.
Put $\widetilde L=L_{\widetilde G_0}$. Applying
Lemma~\ref{lem:triangular} to $G_0$ and $\widetilde G_0$, respectively, gives
\[
 a_{0,0}L\bg=\bb_0,\qquad
 \widetilde a_{0,0}\widetilde L\widetilde\bg
   =\bb_0+\Delta\bb_0.
\]
Subtracting the first equation from the second, multiplying by
$\widetilde a_{0,0}^{-1}\widetilde L^{-1}$, and rearranging gives
\begin{equation}\label{eq:rhs}
 \begin{aligned}
  \widetilde\bg-\bg
  =\frac{a_{0,0}}{\widetilde a_{0,0}}
       (\widetilde L^{-1}L-\Id)\bg
       +\frac{a_{0,0}-\widetilde a_{0,0}}{\widetilde a_{0,0}}\bg
       +\frac{\widetilde L^{-1}\Delta\bb_0}{\widetilde a_{0,0}}.
 \end{aligned}
\end{equation}
It remains to bound $\|\widetilde L^{-1}L-\Id\|$ and
$\|\widetilde L^{-1}\|$. We do so by comparing the Gram matrices
through their coefficient generators.
For every $\bx\in\C^n$,
\begin{equation}\label{eq:toeplitz}
 \|\Tmat_n(\bx)\|\le\|\Tmat_n(\bx)\|_F\le\sqrt n\|\bx\|_2.
\end{equation}
Set $\Delta\mathsf A=[\Tmat_n(\Delta\ba_0)\ \Tmat_n(\Delta\bb_0)]$
and $\widetilde K=K_n(\widetilde G_0)$, so
$\widetilde K=(\mathsf A+\Delta\mathsf A)(\mathsf A+\Delta\mathsf A)^*$.
Since $(U^{-1}\mathsf A)(U^{-1}\mathsf A)^*=\Id$, the relative Gram
perturbation $\widetilde E=U^{-1}(\widetilde K-K)U^{-*}$ satisfies
\begin{align}\label{eq:deltaK}
 \|\widetilde E\|_F
 &\le2\|U^{-1}\Delta\mathsf A\|_F
             +\|U^{-1}\Delta\mathsf A\|_F^2\notag\\
 &\le C\sqrt n\,\alpha^{-1/2}\|\Delta G_0\|_F.
\end{align}
Here \eqref{eq:root-hyp} absorbs the quadratic term and makes
$\|\widetilde E\|_F$ sufficiently small.

We now bound $\|\Id-\widetilde L^{-1}L\|$ directly, obtaining a
sharper estimate than the separate triangular-factor and linear-system
bounds in~\cite[Section~5]{ni2025inverse}.
Let $\widetilde V$ be the positive-diagonal lower triangular Cholesky
factor of $\Id+\widetilde E$. The perturbation bound
of~\cite[Theorem 10.8]{Higham}, applied at the identity,
gives\footnote{For the Hermitian case, replace each entry $x+iy$ by
the real block $\left(\begin{smallmatrix}x&-y\\y&x\end{smallmatrix}\right)$.
This preserves operator norms and positive-diagonal triangular
factorizations, while multiplying Frobenius norms by $\sqrt2$.}
\begin{equation}\label{eq:deltaU}
 \|\widetilde V-\Id\|_F\le C\|\widetilde E\|_F,\qquad
 \widetilde U=U\widetilde V,
\end{equation}
where $\widetilde U\widetilde U^*=\widetilde K$ is its Cholesky
factorization. Put $\widetilde D=\diag\widetilde V$. Since
$\diag\widetilde U=D_U\widetilde D$, the unit lower triangular factor
$\widetilde L$ obeys
\[
 \widetilde L^{-1}L=D_U\widetilde D\widetilde V^{-1}D_U^{-1}.
\]
Using $\|D_U\|\le1$, $\|D_U^{-1}\|\le\alpha^{-1/2}$, and
$\widetilde D\widetilde V^{-1}-\Id
=(\widetilde D-\widetilde V)\widetilde V^{-1}$ gives
\begin{align}\label{eq:deltaL}
 \|\widetilde L^{-1}L-\Id\|
 &\le C\alpha^{-1/2}\|\widetilde E\|_F
 \le C'\sqrt n\,\alpha^{-1}\|\Delta G_0\|_F,\notag\\
 \|\widetilde L^{-1}\|&\le C''\alpha^{-1/2}.
\end{align}
For the last bound, use
$\widetilde L^{-1}=D_U\widetilde D\widetilde V^{-1}U^{-1}$;
both $\widetilde D$ and $\widetilde V^{-1}$ have bounded norm.
Apply \eqref{eq:deltaL} to the error identity \eqref{eq:rhs}.
The change in the scalar denominator contributes at most
$C\alpha^{-1/2}\|\Delta G_0\|_F\|\bg\|_2$; the other terms are
bounded by
$C'\sqrt n\,\alpha^{-1}\|\Delta G_0\|_F\|\bg\|_2$
and $C''\alpha^{-1}\|\Delta\bb_0\|_2$.
Since $\alpha\ge\eta$ and $n\ge1$, these bounds imply
\eqref{eq:root-forward}.
\end{proof}

\section{Proof of the main theorem}\label{sec:closure}

{We finish by proving that every division is defined and closing the
relative error bound. Once the computation is known to complete, we may use the backward error analysis and the well-conditioning of the problem to get an error bound like $\norm{\widehat{\bg} - \bg}\le o(1)(\norm{\widehat{\bg}}+\norm{\bg})$. Then we may use the triangle inequality to absorb the $\norm{\widehat{\bg}}$ term of the right-hand side and get a relative error bound in the form $\norm{\widehat{\bg} - \bg}\le o(1)\norm{\bg}$.}

The next lemma extends the completed-run construction in Lemma~\ref{lem:backward} to partially
visited subtrees. This lemma will be used to show that the floating-point implementation of INLFFT is always under control along the way, ensuring it will not break down due to a zero pivot. The proof of this extension is natural because the proof of Lemma~\ref{lem:backward} does not require the binary tree to be full.

\begin{lemma}[Backward error for a completed prefix]\label{lem:prefix}
Under Assumption~\ref{ass:fft}, let $\|G_0\|_F=1$ and $nu\le c$.
Pause the recursion just before a leaf division, or after the entire run.
Suppose its first $k$ divisions have been defined, and let
$\widehat\bg^{(k)}$ be the computed prefix defined in \eqref{eq:prefix}, and set
\[
 M_k=\max\{B,\|\widehat\bg^{(k)}\|_2\}.
\]
There exists an auxiliary input
$\widetilde G_0^{(k)}=G_0+\Delta G_0^{(k)}$ for which this prefix
satisfies its first $k$ annihilation equations, with
\begin{equation}\label{eq:prefix-backward}
 \|\Delta G_0^{(k)}\|_F\le Cnu,
 \qquad
 \|\Delta\bb_0^{(k)}\|_2\le Cn^{3/2}uM_k.
\end{equation}
If its leading first-column entry is nonzero, the computed prefix is
its first $k$ quotient-defined stripping parameters.
\end{lemma}
\begin{proof}
The construction in Lemma~\ref{lem:compose} extends to partially
visited subtrees. At an entered leaf whose division has not yet run,
take perturbation zero. At a completed leaf, use the division residual
from Lemma~\ref{lem:backward}. A completed subtree uses that lemma's
construction. There are two cases for a partially completed internal node.

If execution is still in its left subtree, extend that subtree's
perturbation by $\mathcal{E}_m^{(s)}$ and use causality. This preserves every
annihilation equation computed so far, with no norm amplification.
If execution has entered its right subtree, the left vector is complete
and Step~\ref{step:right-input} has been executed. Use
\begin{equation}\label{eq:prefix-compose}
 \Delta G_I=(\Id-\mathcal{V}\mathcal{S})\mathcal{E}_m^{(s)}\Delta G_{I_L}
                       +\mathcal{V}(H_I+\Delta G_{I_R}),
 \quad \mathcal{S}=\mathcal{S}_{\widehat\bg_{I_L}}^{(s)},\quad \mathcal{V}=\mathcal{S}^*.
\end{equation}
The right subtree may have completed zero divisions, in which case
its current perturbation can be zero. The proof of
Lemma~\ref{lem:compose} uses the right annihilation equations only
after setting the right input to its perturbed value, so it applies
to any initial segment of those equations as well. All completed
left equations and all completed right equations are consequently
satisfied at the parent.

This finite induction reaches the root without specifying any future
parameter. Every stored block used by an executed Step~\ref{step:right-input} consists of
parameters already in $\widehat\bg^{(k)}$. Lemma~\ref{lem:nodes}
therefore applies with $M=M_k$. At a node whose right subtree has been
entered, the same recurrences \eqref{eq:t-rec} and \eqref{eq:j-rec}
apply, with the original node length $s$ and with $n$ fixed.
An incomplete-left case just passes one child perturbation unchanged,
and an unprocessed leaf has zero perturbation. Thus the same majorants
$Csu$ and $C'(s^{3/2}+\sqrt n\,s)uM_k$ cover every visited
subtree, including partial ones. Taking $s=n$ proves
\eqref{eq:prefix-backward}.
Lemma~\ref{lem:annihilation} gives the quotient interpretation when the
initial first-column coefficient is nonzero. In particular, neither estimate assumes a
lower bound for any future arithmetic pivot.
\end{proof}

\begin{proof}[Proof of Theorem~\ref{thm:main}]
At the leaf $[k,k+1)$, write
$\widehat p_k:=\widehat a_{0,[k,k+1)}$ for the computed pivot.
We first show that every such pivot stays away from zero, and then deduce
the relative error bound by combining backward error and conditioning
estimates with an absorption argument.

\emph{Existence of every division.}
For the proof, stop just before the first leaf division whose pivot
$\widehat p_k$ has modulus at most $\sqrt\eta/2$.
All preceding divisions are defined. Lemma~\ref{lem:prefix}
constructs $\widetilde G_0^{(k)}$ with total perturbation at most
$Cnu\le\sqrt\eta/8$, by \eqref{eq:smallness}.
Its leading first-column coefficient has modulus at least
$7\sqrt\eta/8$. Its first $k$ parameters are the computed ones, so
its pivot just after those $k$ steps obeys
\[
 |\widetilde p_k|=
 |\widetilde a_{0,0}^{(k)}|
        \prod_{j=0}^{k-1}\rho(\widehat\gamma_j)
 \ge7\sqrt\eta/8.
\]
{To compare this pivot with the computed one, fix the path from the
root to $I=[k,k+1)$. Starting from
$\widetilde G_{[0,n)}=\widetilde G_0^{(k)}$, define auxiliary states
$\widetilde G_J$ along this path by the left projections and exact
stripping maps with the same computed parameters as the original run.
Every right edge uses a completed block from
$\widehat\bg^{(k)}$, so all these maps are already defined at the pause.
Since the first $k$ exact stripping parameters of $\widetilde G_0^{(k)}$
are $\widehat\bg^{(k)}$, causality identifies the leading first-column
entry of $\widetilde G_I$ with $\widetilde p_k$.}

{For an edge $J\to J'$ on this path, put $s=|J|$ and
$m=\lceil s/2\rceil$. The input differences satisfy
\[
 \widehat G_{J'}-\widetilde G_{J'}=
 \begin{cases}
 \mathcal{P}_m^{(s)}(\widehat G_J-\widetilde G_J),&J'=J_L,\\[2pt]
 \mathcal{S}_{\widehat\bg_{J_L}}^{(s)}(\widehat G_J-\widetilde G_J)+H_J,
     &J'=J_R.
 \end{cases}
\]
Both maps are contractions, by Lemma~\ref{lem:unitary} and the
definition of $\mathcal{P}_m^{(s)}$. Summing the executed right-edge defects
using \eqref{eq:node-bounds} and \eqref{eq:path-sums} therefore gives
\begin{equation}\label{eq:shadow}
 \|\widehat G_I-\widetilde G_I\|_F
 \le Cnu+\|\Delta G_0^{(k)}\|_F.
\end{equation}
Only the total bounds enter this estimate, independently of the
computed parameter sizes. Consequently,
\[
 |\widehat p_k-\widetilde p_k|
 \le\|\widehat G_I-\widetilde G_I\|_F
 \le Cnu+\|\Delta G_0^{(k)}\|_F
 \le\sqrt\eta/8.
\]
}
Thus $|\widehat p_k|\ge3\sqrt\eta/4$.\footnote{A closer examination of
 the construction in Lemma~\ref{lem:prefix} shows that it actually gives
 $\widehat p_k=\widetilde p_k$.}
This contradicts the stopping criterion. There is no such first pivot,
so the original recursion completes.

\emph{Relative error by absorption.}
Set $M=\max\{B,\|\widehat\bg\|_2\}$.
{For the now completed run, Lemma~\ref{lem:backward} constructs a
nearby root with $\|\Delta G_0\|_F\le Cnu$ and
$\|\Delta\bb_0\|_2\le C'n^{3/2}uM$.
Condition~\eqref{eq:smallness} ensures that \eqref{eq:root-hyp} holds.
By Lemma~\ref{lem:root}, the perturbed leading coefficient is nonzero,
so Lemma~\ref{lem:backward} identifies its exact sequence with
$\widehat\bg$. Substitution into \eqref{eq:root-forward} gives}
\begin{equation}\label{eq:root-algorithm}
 \|\widehat\bg-\bg\|_2\le\theta M+C\eta^{-1}n^{3/2}u\|\bg\|_2,\qquad
 \theta=C\eta^{-1}n^{3/2}u.
\end{equation}
By \eqref{eq:gamma-B} and the triangle inequality,
\[
 M\le\|\bg\|_2+\|\widehat\bg-\bg\|_2.
\]
Substitution into \eqref{eq:root-algorithm} yields
\[
 \|\widehat\bg-\bg\|_2\le\theta \|\widehat\bg-\bg\|_2+C'\eta^{-1}n^{3/2}u\|\bg\|_2.
\]
Condition \eqref{eq:smallness} ensures $\theta\le1/2$, so
\begin{equation}\label{eq:absorb}
 \|\widehat\bg-\bg\|_2\le\frac{C'}{1-\theta}\eta^{-1}n^{3/2}u\|\bg\|_2
 \le2C'\eta^{-1}n^{3/2}u\|\bg\|_2.
\end{equation}
This proves \eqref{eq:main} after fixing $C_*$ sufficiently large.
The product and node
estimates require $nu\le c$; root comparison requires
$\eta^{-1/2}n^{3/2}u\le c_1$; absorption requires
$\eta^{-1}n^{3/2}u\le c_2$; and the pivot margins require
$\eta^{-1/2}nu\le c_3$. All follow from \eqref{eq:smallness}
after fixing the absolute constants $C_*,c_*$.
\end{proof}

\begin{proof}[Proof of Corollary~\ref{cor:bits}]
It suffices to require
$C_*\eta^{-1}n^{3/2}2^{-r}\le\min\{\epsilon,c_*\}$.
Taking logarithms gives the claimed inequality after increasing the
absolute additive constant.
\end{proof}

\section{Conclusion and discussion}
We establish the forward stability of the INLFFT algorithm with a relative
error bound of $O(n^{3/2}\eta^{-1}u)$ under the assumptions of
Theorem~\ref{thm:main}. Consequently,
$O(\log(n\eta^{-1}\epsilon^{-1}))$ bits of precision suffice to achieve
relative accuracy $\epsilon$.

The earlier analysis in~\cite[Theorem 5.6]{ni2025inverse} gives a
quasi-polynomial error amplification factor
$\exp\bigl(O(\log n\log(n\eta^{-1}))\bigr)$.
That analysis constructs a perturbed version of \eqref{eq:triangular}
at each node:
\[
 (L_{\widehat G_I}+\Delta L_I)\widehat\bg_I
 = (\widehat\bb_I+\Delta\bb_I)/\widehat a_{0,I},
\]
where $L_{\widehat G_I}$ is the exact unit lower triangular factor associated
with $\widehat G_I$, as defined in Section~\ref{sec:root}, and
$\widehat a_{0,I}$ is its input pivot.
The recursive estimate also involves the forward error
$\norm{\widetilde\bg_{I_L}-\widehat\bg_{I_L}}$ in the left child
(see Remark~\ref{rmk:compare}), introducing a polynomial amplification
factor at each level of the recursion.
Avoiding this repeated amplification within that framework may require
exploiting additional structure in the perturbation matrix $\Delta L_I$.
Our analysis instead perturbs the coefficient pair $\widehat G_I$ directly
and uses the adjoint lift in Lemma~\ref{lem:compose} to combine the child
perturbations with the local FFT defect.

Fast inverse NLFT algorithms also apply beyond the outer setting.
In inverse scattering applications, solitons contribute Blaschke factors
to the analytic scattering coefficient.
Given the discrete eigenvalues and norming constants, fast layer peeling
can be combined with a fast Darboux transformation to recover signals
with solitons~\cite{vaibhav2018fast}.
Extending our stability analysis to such algorithms is an interesting
direction for future work.

\section*{Acknowledgements}
The authors are supported by the U.S. Department of Energy, Office of
Science, Accelerated Research in Quantum Computing Centers, Quantum
Utility through Advanced Computational Quantum Algorithms, Grant
No.~DE-SC0025572.

The authors used GPT 6 Astra and GPT 5.6 Sol to explore proof strategies,
carry out calculations, and improve the exposition. They are responsible for
checking the mathematical results and for the final presentation.

\begingroup
\small
\bibliographystyle{amsalpha}
\bibliography{ref}
\endgroup
\end{document}